\documentclass[11pt,reqno]{amsart}
\usepackage[a4paper,margin=28mm]{geometry}
\usepackage[T1]{fontenc}
\usepackage{lmodern}
\usepackage{amsmath,amssymb,amsthm}
\numberwithin{equation}{section}
\usepackage[colorlinks=true,linkcolor=blue,citecolor=blue,urlcolor=blue]{hyperref}
\newtheorem{theorem}{Theorem}[section]
\newtheorem{proposition}[theorem]{Proposition}
\newtheorem{lemma}[theorem]{Lemma}
\newtheorem{corollary}[theorem]{Corollary}
\theoremstyle{remark}
\newtheorem{remark}[theorem]{Remark}
\newcommand{\CC}{\mathbb C}
\newcommand{\R}{\mathbb R}
\newcommand{\D}{\mathbb D}
\newcommand{\T}{\mathbb T}
\newcommand{\HH}{\mathcal H}
\newcommand{\PP}{\mathcal P}
\newcommand{\Clog}{C_{\log}}
\newcommand{\Vlog}{V_{\log}}
\newcommand{\supp}{\operatorname{supp}}
\newcommand{\Rcap}{\operatorname{Cap}}
\newcommand{\Lip}{\operatorname{Lip}}
\newcommand{\diam}{\operatorname{diam}}
\newcommand{\arctanh}{\operatorname{arctanh}}
\title[Capacities under holomorphic motions]{Capacities under holomorphic motions}
\author[W.-H. Ai]{Wen-hui Ai}
\address{Key Laboratory of Computing and Stochastic Mathematics (Ministry of Education), School of Mathematics and Statistics, Hunan Normal University, Changsha, Hunan 410081, P. R. China.}
\email{awhxyz123@163.com}

\makeatletter
\@namedef{subjclassname@2020}{\textup{2020} Mathematics Subject Classification}
\makeatother
\thanks{The research is supported in part by the NNSF of China (Nos. 12371072 and 12201206), the Hunan Provincial NSF (Nos. 2024JJ6301 and 2024JJ3023)}
\begin{document}
\begin{abstract}
For $m\ge2$, we characterize the relatively closed sets that occur as discontinuity sets of Euclidean logarithmic capacity under holomorphic motions in $\CC^m$: they are exactly the sets with empty interior. Every such set can be realized by ambient homeomorphisms even when all images have Hausdorff dimension $2m$ and their capacities have a common positive lower bound. In the plane we construct a motion for which Riesz capacity is discontinuous along an entire parameter diameter. For regular curves the equilibrium problem is more stable. Under $C^2$ deformations of finite unions of disjoint $C^{2,\alpha}$ curves, the pulled-back equilibrium measures are locally Lipschitz in $H^{-1/2}$ and log-capacity is locally $C^{1,1}$. An explicit change of equilibrium support shows that this last estimate is sharp.
\end{abstract}

\maketitle
\enlargethispage{3pt}

\section{Introduction}\label{sec:intro}

\subsection{Holomorphic motions}

Ma\~n\'e, Sad and Sullivan introduced holomorphic motions in their study of the stability of rational maps \cite{MSS}. A repelling periodic point persists and depends holomorphically on a small perturbation of the map. Their $\lambda$-lemma extends a motion to the closure of its domain and gives joint continuity and quasiconformal regularity. In stable families, it thereby extends conjugacies on repelling periodic points to the Julia sets.

Sullivan and Thurston \cite{ST} extended a holomorphic motion to the sphere after restricting the parameter disk. S\l{}odkowski \cite{Slodkowski} removed this restriction. The resulting maps are quasiconformal, with dilatation at most $(1+|\lambda|)/(1-|\lambda|)$ \cite[Ch.~12]{AIM}. These extension theorems allow one to study the geometry of moving sets through quasiconformal maps, even when the sets themselves have no smooth structure. For motions of the sphere fixing infinity, area and Hausdorff dimension vary continuously \cite[Theorem 1.2]{RYA}. For logarithmic and Riesz capacities the difficulty lies in the singularity of the energy kernel on the diagonal. Holomorphic dependence of individual points does not by itself control these singular interactions. We ask when a motion preserves finite energy, when capacity varies continuously, and how the equilibrium measure changes under additional geometric regularity.

We use $\D=\{\lambda\in\CC:|\lambda|<1\}$ and $\T=\partial\D$. Following \cite[Definition 2.2]{P23}, a \emph{holomorphic motion} of $A\subset\CC^m$ is a jointly continuous map $F:\D\times A\to\CC^m$ such that $F_0$ is the identity on $A$, $F_\lambda$ is injective for each $\lambda$, and $\lambda\mapsto F_\lambda(x)$ is holomorphic for each $x\in A$. Spatial holomorphy is not required. Write $K_\lambda=F_\lambda(K)$. Throughout, $\CC^m$ is identified with $\R^{2m}$ with its Euclidean norm.

\subsection{Capacities}

Our main objects are Euclidean logarithmic capacity and its equilibrium measures. Riesz capacities provide a comparison in which the strength of the diagonal singularity can be varied. Analytic and harmonic capacities connect the deformation problem with removable singularities and approximation. These two classes of capacity test different properties: energy capacities detect measures of finite energy, whereas analytic and harmonic capacities characterize removability for specified function classes. Studying them under the same motion distinguishes stability of energy from stability of removability.

Logarithmic and Newtonian capacities originate in electrostatics. Up to normalization, the kernels $\log(1/|x-y|)$ in the plane and $|x-y|^{2-d}$ in dimension $d\ge3$ are fundamental solutions of the Laplace equation. Minimizing the energy of a unit charge on a compact conductor gives its equilibrium measure and determines its capacity. Sets of zero capacity form the exceptional sets in many results on potentials and boundary values of harmonic functions \cite{Landkof,Ransford}.

In the plane, logarithmic capacity also equals transfinite diameter and the Chebyshev constant. In particular, for a nonempty compact set $E\subset\CC$,
\[
\Clog(E)=\lim_{n\to\infty}
\left(\inf_{p(z)=z^n+\cdots}\|p\|_E\right)^{1/n},
\qquad \|p\|_E=\max_E|p|.
\]
Thus capacity determines the asymptotic minimum norm of monic polynomials on $E$; see \cite[Section 1]{Saff} for this form of the Fekete--Szeg\H{o} theorem and its applications to approximation. If the unbounded component of $\widehat\CC\setminus E$ is simply connected and its complement contains at least two points, capacity is the positive leading coefficient of the conformal map from the exterior unit disk onto that component, normalized at infinity \cite[Ch.~5]{Ransford}.

Replacing the logarithmic kernel by $|x-y|^{-s}$ gives the Riesz energy problem. The exponent $s$ determines how strongly the energy penalizes concentration near the diagonal. Frostman's theorem relates finite energy to Hausdorff dimension, and the choice $s=d-2$ gives Newtonian capacity when $d\ge3$. We use the following normalizations.

For a nonempty compact set $K\subset\R^d$, let $\PP(K)$ denote the Borel probability measures on $K$ and put
\begin{align}
 \Vlog(K)&=\inf_{\mu\in\PP(K)}
  \iint\log\frac1{|x-y|}\,d\mu(x)d\mu(y),
 &\Clog(K)&=e^{-\Vlog(K)},\label{eq:logdef}\\
 V_s(K)&=\inf_{\mu\in\PP(K)}
  \iint |x-y|^{-s}\,d\mu(x)d\mu(y),
 &\Rcap_s(K)&=V_s(K)^{-1},\quad 0<s<d.\label{eq:rieszdef}
\end{align}
Write $I_{\log}(\mu)$ and $I_s(\mu)$ for the two energy integrals. The diagonal kernels have value $+\infty$, with $e^{-\infty}=0$. On a bounded set the logarithmic kernel is bounded below, so its energy is a well-defined element of $(-\infty,+\infty]$. A measure attaining the infimum is an \emph{equilibrium measure}; the minimum $\Vlog$ is the Robin constant. Finite-energy measures are nonatomic, so every finite set has zero capacity.

Both capacities scale as
\begin{equation}\label{eq:scaling}
 \Clog(rK)=r\Clog(K),\qquad \Rcap_s(rK)=r^s\Rcap_s(K),\quad r>0,
\end{equation}
and are preserved by translations and orthogonal maps. Our $\Rcap_s$ scales as length to the power $s$; some authors use $V_s^{-1/s}$. For $d\ge3$, $s=d-2$ gives Newtonian capacity up to a dimensional factor. The capacity in \eqref{eq:logdef} is the Euclidean logarithmic capacity of \cite{P23}; it is not Bedford--Taylor capacity.

Frostman's energy theorem gives $\Rcap_s(K)=0$ if $\dim_H K<s$ and $\Rcap_s(K)>0$ if $\dim_H K>s$; equality of dimension and exponent does not decide positivity \cite[Ch.~II]{Landkof}. Jensen's inequality gives, for every finite $s$-energy probability measure,
\[
I_{\log}(\mu)\le s^{-1}\log I_s(\mu),\qquad
\Clog(K)\ge\Rcap_s(K)^{1/s}.
\]
The first inequality follows by applying Jensen to the logarithm of $|x-y|^{-s}$; the second follows by minimizing. Positive Riesz capacity therefore implies positive logarithmic capacity. This inequality relates positivity of the two capacities, but gives no implication between their continuity properties.

Analytic capacity was introduced by Ahlfors in 1947 to study Painlev\'e's problem: which compact subsets of the plane are removable for bounded holomorphic functions? See \cite[Introduction]{Y25} for the historical account. Area alone does not answer this question, and the case of Hausdorff dimension one requires finer geometric information. Tolsa's positive-measure characterization and semiadditivity theorem \cite{T03} relate analytic capacity to bounded Cauchy transforms and provide a solution in terms of measures supported on the set.

Continuous analytic capacity was introduced by Erokhin and Vitushkin in the 1950s to study uniform rational approximation \cite[Introduction]{Y25}. Here one asks which functions continuous on a compact set and holomorphic in its interior can be uniformly approximated by rational functions with poles outside the set. Capacities of portions of the complement occur in the localization criteria for this problem \cite{T04}. For a compact set $E\subset\CC$, analytic capacity is defined by
\[
 \gamma(E)=\sup\bigl\{|f'(\infty)|: f\in H^\infty(\widehat\CC\setminus E),\ |f|\le1,\ f(\infty)=0\bigr\},
\]
where $f'(\infty)=\lim_{z\to\infty}z(f(z)-f(\infty))$ is the coefficient of $1/z$ in the Laurent expansion of $f$ at infinity, and $H^\infty(\widehat\CC\setminus E)$ denotes the bounded holomorphic functions on the complement of $E$. The \emph{continuous analytic capacity} $\alpha(E)$ is defined by the same supremum with the additional requirement that $f$ extend continuously to $\widehat\CC$; hence $\alpha\le\gamma$. The condition $\gamma(E)=0$ characterizes the compact sets that are removable for bounded analytic functions (Painlev\'e's problem). For example, $\Clog(\T)=\gamma(\T)=1$ whereas $\alpha(\T)=0$. More generally, $\alpha$ vanishes on compact sets of finite length, while such sets may have positive analytic capacity \cite{Y25}. We use this difference between $\alpha$ and $\gamma$ in the harmonic-capacity construction.

For harmonic functions, removability also depends on the regularity imposed across the exceptional set. The Lipschitz and $C^1$ harmonic capacities were developed in connection with harmonic approximation and studied by Mattila and Paramonov \cite{MP}. Their null sets are precisely the removable compact sets for the respective classes \cite[Proposition 2.2]{MP}. Unlike a direct analogue of analytic capacity, they remain nontrivial in higher dimensions; Hartogs extension obstructs the former approach (Remark~\ref{rem:hartogs}).

The admissible harmonic functions have bounded gradients. The resulting capacities are homogeneous of degree $d-1$, whereas Newtonian capacity has degree $d-2$. If $\HH^{d-1}(E)=0$, the Lipschitz harmonic capacity vanishes; if $\dim_H E>d-1$, both harmonic capacities are positive \cite[Introduction]{MP}. The critical dimension $d-1$ leads to questions about singular integrals and rectifiability; see D\k{a}browski and Tolsa \cite{DT} for the metric-geometric characterization of Lipschitz harmonic capacity and its bi-Lipschitz comparability, and \cite[Section 5]{T26} for an account of these results.

For the harmonic capacities we use the normalization of \cite[Section 2]{MP}. For compact $K\subset\R^d$, set
\begin{equation}\label{eq:harmdef}
 \kappa_d(K)=\sup_{u\in\mathcal A_d(K)}|\langle\Delta u,1\rangle|,
 \qquad
 \kappa_d^c(K)=\sup_{u\in\mathcal A_d(K)\cap C^1(\R^d)}|\langle\Delta u,1\rangle|,
\end{equation}
where $\mathcal A_d(K)$ consists of real $u\in\Lip_{\mathrm{loc}}(\R^d)$ with
\[
 \supp\Delta u\subset K,\qquad \|\nabla u\|_\infty\le1,
 \qquad \nabla u(x)\longrightarrow0\quad(|x|\longrightarrow\infty).
\]
The Laplacian is distributional. The pairing with $1$ means pairing with a smooth compactly supported function equal to one near $K$; it is independent of that choice and does not require $\Delta u$ to be a measure. In \cite{MP} these capacities are denoted $\kappa'_d$ and $\kappa_d$. Since the $C^1$ class is smaller, $\kappa_d^c\le\kappa_d$. Both are monotone under inclusion and homogeneous of degree $d-1$: $\kappa_d(rK)=r^{d-1}\kappa_d(K)$, as one checks by rescaling the admissible functions.

In the plane, $\kappa_2\asymp\gamma$ and $\kappa_2^c\asymp\alpha$. Multiplication by a cube gives the higher-dimensional comparisons in Proposition~\ref{prop:products}. These estimates will transfer planar discontinuity examples to harmonic capacities in $\CC^m$.

\subsection{Main results}

Ransford, Younsi and Ai \cite[Theorems 1.3 and 1.4]{RYA} proved that logarithmic capacity varies continuously under planar holomorphic motions, whereas analytic capacity need not. Younsi \cite[Theorem 1.3 and Corollary 1.4]{Y25} proved the corresponding discontinuity for continuous analytic capacity. Planar condenser capacity is continuous under holomorphic motions \cite{PC}; its energy variation was studied in \cite{PI}. Thus continuity depends on the capacity, even within the planar theory.

Pouliasis \cite[Theorem 3.2]{P23} proved upper semicontinuity of Euclidean logarithmic capacity under the higher-dimensional motions defined above. He also proved that the Robin constant is superharmonic \cite[Theorem 4.1]{P23}; equivalently, the logarithm of capacity is subharmonic. The discontinuities permitted by upper semicontinuity can occupy a set of positive planar area. The next theorem prescribes the polar parameters and identifies the discontinuities as their limit points in $\D$.

\begin{theorem}[Logarithmic capacity in higher dimension]\label{thm:logjump}
Let $Z=\{a_j:j\ge1\}\subset\D\setminus\{0\}$ consist of distinct points, each isolated in $Z$, and write $A=\overline Z^{\,\D}\setminus Z$, where the closure is relative to $\D$. For every $m\ge2$ there exist a compact $K\subset\CC^m$ and a jointly continuous holomorphic motion $F:\D\times\CC^m\to\CC^m$ by ambient homeomorphisms such that
\begin{equation}\label{eq:logjump}
\Clog(K)>0,\qquad
\Clog(F_\lambda(K))=0\quad\Longleftrightarrow\quad\lambda\in Z.
\end{equation}
The set of discontinuities of $\lambda\mapsto\Clog(F_\lambda(K))$ is exactly $A$. If $A$ is nonempty, the capacities on $A$ have a common positive lower bound.
\end{theorem}

Taking $a_j\to0$ gives an isolated discontinuity at the base point. In general, upper semicontinuity and Baire's theorem force every relatively closed discontinuity set to have empty interior. Conversely, every such set $A$ can be realized, including sets of positive area (Corollary~\ref{cor:prescribedclosed}). Joint continuity forces the images of $K$ to vary continuously in the Hausdorff metric, and injectivity keeps the holomorphic trajectories disjoint. The construction prescribes the polar parameters under both constraints. Adjoining a stationary ball then gives a motion with the same discontinuity set for which every image has full Hausdorff dimension and capacity bounded away from zero (Corollary~\ref{cor:positivejump}).

The distinction between the logarithmic and Riesz kernels already appears in the plane. A lower H\"older bound transforms a logarithmic singularity into a constant multiple of itself, but increases the exponent of a Riesz singularity. Thus the planar geometric control that ensures logarithmic continuity need not preserve a fixed Riesz energy. The next theorem shows that even a strict dimension gap at every parameter is insufficient.

\begin{theorem}[Dimension alone does not imply Riesz continuity]\label{thm:rieszjump}
For every $0<s<2$ there exist a compact $L\subset\CC$ and a holomorphic motion $h$ of $\widehat\CC$, fixing infinity, such that
\[
\dim_H h_\lambda(L)=2\quad(\lambda\in\D),\qquad
\lim_{t\downarrow0}\Rcap_s(h_t(L))<\Rcap_s(L).
\]
The parameter $t$ in this limit is real and positive.
One can choose a compact $E\subset L$ such that, writing $E_\lambda=h_\lambda(E)$,
\[
\Rcap_s(E_\lambda)>0\quad\Longleftrightarrow\quad\operatorname{Re}\lambda\le0.
\]
Its $s$-capacity is discontinuous at every point of the imaginary diameter of $\D$, although $\lambda\mapsto\dim_H E_\lambda$ is real-analytic. Proposition~\ref{prop:rieszphase} gives the dimension and the positivity criterion for every Riesz exponent.
\end{theorem}

Proposition~\ref{prop:energyapprox} gives a sufficient condition in terms of near-minimizing measures. Averaging over small balls verifies this condition under the relative mass bounds \eqref{eq:relativegrowth}; regular subsets carrying nearly all the equilibrium mass also suffice (Corollary~\ref{cor:regularsupport}). Corollary~\ref{cor:regularmotion} gives continuity of every planar Riesz capacity $\Rcap_s$, $0<s<2$, at any parameter whose image is Ahlfors regular. Regularity of the other image sets is not required. Under the stronger hypothesis of uniformly bounded higher energies for pulled-back equilibrium measures, Proposition~\ref{prop:modulus} gives an explicit H\"older modulus. The quasiconformal distortion estimates of Astala, Clop, Tolsa, Uriarte-Tuero and Verdera \cite{ACTUV} compare capacities with different indices; their relation to this example is discussed in Remark~\ref{rem:actuv}.

The preceding results concern minimum energies. For capacities defined through removability, a different comparison is available. Combining the planar examples of Younsi \cite[Theorem 1.3 and Proposition 1.5]{Y25} with the product theorem of Mattila and Paramonov \cite[Theorem 3.1]{MP}, we obtain a single motion with discontinuous harmonic capacities and continuous logarithmic capacity.

\begin{theorem}[Discontinuity]\label{thm:main}
For every $m\ge2$ there exist a compact set $K\subset\CC^m$, a holomorphic motion $H:\D\times\CC^m\to\CC^m$, constants $a,b>0$ and a sequence $\lambda_j\to0$, $\lambda_j\ne0$, such that
\begin{align}
 \kappa_{2m}(K)&\ge a,&
 \kappa_{2m}(H_{\lambda_j}(K))&<a/2,\label{eq:lipjump}\\
 \kappa_{2m}^c(K)&=0,&
 \kappa_{2m}^c(H_\lambda(K))&\ge b\quad(0<|\lambda|<1).
 \label{eq:cjump}
\end{align}
Nevertheless, $\lambda\mapsto\Clog(H_\lambda(K))$ is positive and continuous on $\D$, and its logarithm is subharmonic.
\end{theorem}

Thus $\kappa_{2m}$ is not lower semicontinuous at zero, and $\kappa_{2m}^c$ is not upper semicontinuous there; Proposition~\ref{prop:stability} preserves both jumps after a holomorphic shear, giving nonproduct examples. The local removability characterization of Mattila and Paramonov \cite[Proposition 2.2]{MP} turns \eqref{eq:cjump} into the statement that a holomorphic motion can destroy removability for the $C^1$ harmonic capacity (Corollary~\ref{cor:removability}). Rebasing the B\"ottcher motion used in the construction shows likewise that a set of zero Lipschitz harmonic capacity can be moved to one of positive capacity (Proposition~\ref{prop:upward}); this is a statement about null sets, and by itself it does not yield a discontinuity.

For the Riesz capacities of the same B\"ottcher motion the base circle is the regular case: Corollary~\ref{cor:regularmotion} applies directly, and Proposition~\ref{prop:riesz} records the convergence $\Rcap_s(J_{\lambda/4})\to\Rcap_s(\T)$ for every $0<s<2$, together with the identification of the equilibrium measure and the value $\Clog(J_{\lambda/4})=1$. Thus the Riesz capacities are continuous at the circle, whereas Theorem~\ref{thm:rieszjump} shows that full dimension of every image does not ensure continuity.

We next turn from the value of capacity to the measures that attain it. The logarithm of logarithmic capacity is subharmonic under holomorphic motions; its harmonicity is an equality case that constrains both the transport of equilibrium mass and the geometry of its support. The criterion in \cite[Theorem 4.1]{P23} imposes harmonicity of the logarithmic distance for all distinct pairs in $K$. Proposition~\ref{prop:isolated} shows that this requirement is too strong: points outside the equilibrium support can move without affecting capacity. Restricting the pairwise condition to that support gives the following characterization.

\begin{theorem}[Harmonicity]\label{thm:equality}
Let $F:\D\times K\to\CC^m$ be a holomorphic motion of a nonempty compact set, and suppose $\Clog(K)>0$. Then $\lambda\mapsto\log\Clog(K_\lambda)$ is finite and harmonic on $\D$ if and only if there is a logarithmic equilibrium probability measure $\nu$ on $K$ such that:
\begin{enumerate}
\renewcommand{\labelenumi}{(\roman{enumi})}
\item $(F_\lambda)_*\nu$ is an equilibrium measure on $K_\lambda$ for every $\lambda\in\D$;
\item for every distinct $x,y\in\supp\nu$, the function
$\lambda\mapsto\log|F_\lambda(x)-F_\lambda(y)|$ is harmonic on $\D$.
\end{enumerate}
In the necessity direction every equilibrium measure at the base parameter has these properties. Condition (ii) is equivalent to the existence, for each such pair, of a nowhere-zero holomorphic scalar function $a_{x,y}$ on $\D$ with $a_{x,y}(0)=1$ and
\begin{equation}\label{eq:direction}
F_\lambda(x)-F_\lambda(y)=a_{x,y}(\lambda)(x-y).
\end{equation}
\end{theorem}

Equation~\eqref{eq:direction} says that every chord of the equilibrium support retains its complex direction. If the support is not contained in a complex affine line, these chordwise identities have a common scalar factor: the motion is scalar-affine on the support, and the capacity scales by the modulus of that factor (Corollary~\ref{cor:rigidity}). The exclusion of a complex affine line is necessary. The motion $F_\lambda(z,0)=(z+q\lambda/z,0)$ of $\T\times\{0\}$, with $0<q<1$, has constant logarithmic capacity but is not scalar-affine for $\lambda\ne0$; see Section~\ref{sec:harmonic}. In particular, the rigidity conclusion has no planar counterpart of this form.

The preceding results leave open how smoothly equilibrium measures can vary when the moving sets are regular. On a $C^{2,\alpha}$ embedded curve, $0<\alpha<1$, pulling the logarithmic energy back to the circle separates a fixed singular kernel from a regular perturbation. Coercivity on $H^{-1/2}_0$ then gives local Lipschitz dependence of equilibrium measures and $C^{1,1}$ dependence of log-capacity under $C^2$ deformations, without a full-support assumption (Theorem~\ref{thm:smoothstability}). The result extends to finite disjoint unions of curves. An ambient linear holomorphic motion of three circles has an explicit support transition at which log-capacity fails to be $C^2$ (Theorem~\ref{thm:supporttransition}). Thus smoothness of the moving set does not prevent the equilibrium constraint from limiting higher parameter regularity.

Polynomial graphs make this constraint accessible through a Fredholm equation. Its unique signed solution is analytic, and its nonnegativity is equivalent to full support of the equilibrium measure. Proposition~\ref{prop:coefficientpositive} gives a finite coefficient test for strict positivity, including mixed quadratic graphs with full support at every parameter. When the signed density has a transverse zero of order $2k$, Theorem~\ref{thm:contactorder} gives an energy deficit of order $t^{2+1/k}$ and a quantitative estimate for the correction to the equilibrium measure. This is a conditional description of the critical behavior; a concrete polynomial satisfying the contact hypotheses is not constructed here. The explicit three-circle transition establishes sharpness for several components, not for a single polynomial graph.

Section~\ref{sec:continuity} develops the discontinuity constructions, the sufficient energy criteria for continuity, and the comparison with harmonic capacities. Section~\ref{sec:harmonic} first proves the support criterion for harmonicity and its rigidity consequence. It then treats stability on regular curves, the explicit support transition, and the positivity and critical behavior of equilibrium measures on polynomial graphs. The final examples delimit the rigidity statement and distinguish logarithmic from Newtonian capacity.

\section{Continuity and discontinuity}\label{sec:continuity}

\subsection{Logarithmic capacity in higher dimension}

The construction uses two coordinates. The first gives a uniform energy bound on the accumulation set and loses its tail at each prescribed zero. The second distinguishes the codes throughout the motion.

\begin{proof}[Proof of Theorem~\ref{thm:logjump}]
It suffices to work in \(\mathbb C^2\). Indeed, for \(m>2\), embed \(K\) as \(K\times\{0\}\subset\mathbb C^m\) and extend the motion by \(\widetilde F_\lambda(z,w)=(F_\lambda(z),w)\). This embedding preserves Euclidean distances and hence logarithmic energies and capacities, so all the asserted properties remain unchanged.

The limit points of $Z$ in $\D$ form the relatively closed set $A$, disjoint from $Z$. Put $S=A\cup\{0\}$ and
\[
d_j=\min\{1,\operatorname{dist}(a_j,S)\},\qquad
L_j=\lceil\log(1/d_j)\rceil .
\]
Each $d_j$ is positive. Starting from $N_0=0$, choose $N_j=N_{j-1}+1+L_j$.
Since $N_j\ge j+L_j$ and $L_j\le 2^{L_j}$, we have
\begin{equation}\label{eq:insertionbudget}
2^{-N_j}\log(1/d_j)\le 2^{-N_j}L_j\le2^{-j}.
\end{equation}
Using the distance to $S$ makes this estimate uniform on $S$, even when $S$ has positive area.

Give $\Omega=\{0,1\}^{\mathbb N}$ the product topology and put
\begin{equation}\label{eq:logcoefficients}
p_n(\lambda)=8^{-n}\prod_{N_j\le n}(a_j-\lambda),\qquad b_n=e^{-4^n}.
\end{equation}
Define
\begin{equation}\label{eq:logcoding}
X_\lambda(\omega)=\left(\sum_{n\ge1}\omega_np_n(\lambda),\sum_{n\ge1}\omega_nb_n\right).
\end{equation}
Put $q=1/4$ and $p_0=1$. At each step the multiplier is $1/8$ or $(a_j-\lambda)/8$. Its modulus is at most $q$ throughout $\D$, so $|p_{n+1}|\le q|p_n|$ and $|p_n|\le q^n$. The series converge uniformly and define a jointly continuous map holomorphic in the parameter. Since $b_{n+1}/b_n\le e^{-12}<1/2$, the second coordinate distinguishes different codes. Thus $K=X_0(\Omega)$ is compact and $F_\lambda(X_0(\omega))=X_\lambda(\omega)$ defines a holomorphic motion.

Whenever $p_n(\lambda)\ne0$, codes first differing at $n$ have first coordinates differing by at least
\[
|p_n(\lambda)|-\sum_{k>n}|p_k(\lambda)|\ge c_q|p_n(\lambda)|,\qquad c_q=1-\frac{q}{1-q}>0.
\]
Two independent fair Bernoulli codes first differ at $n$ with probability $2^{-n}$. Let $\nu_\lambda$ be the pushforward of the fair product probability by $X_\lambda$. For $\lambda\in S$ we have $|a_j-\lambda|\ge d_j$, so
\begin{align}\label{eq:logbaseenergy}
I_{\log}(\nu_\lambda)
&\le \log(1/c_q)+\sum_{n\ge1}2^{-n}
   \left(n\log 8+\sum_{N_j\le n}L_j\right)\\
&=\log(1/c_q)+2\log 8+\sum_{j\ge1}2^{1-N_j}L_j
\le \log(1/c_q)+2\log 8+2.\notag
\end{align}
All terms in the double sum are nonnegative, so Tonelli's theorem applies. Exponentiating the negative of this upper bound gives a common positive lower bound for capacity on $S$.

Fix $j\ge1$. At $\lambda=a_j$, all $p_n(a_j)$ with $n\ge N_j$ vanish. For an integer $N\ge N_j$, partition $K_{a_j}$ into its $2^N$ cylinder sets determined by the first $N$ digits. Within each cylinder the first coordinate is constant, and its diameter is at most
\[
\sum_{n>N}b_n\le2e^{-4^{N+1}}.
\]
Since $b_n\le q^n$ and $\sum_{n\ge1}q^n<1$, all the images have diameter less than $2$. If $\mu$ is any probability measure on $K_{a_j}$ and $q_\tau$ are its cylinder masses, the nonnegative kernel $\log(2/|x-y|)$ therefore satisfies
\[
I_{\log}(\mu)+\log2
\ge4^{N+1}\sum_{\tau\in\{0,1\}^N}q_\tau^2
\ge4^{N+1}2^{-N}.
\]
Letting $N\to\infty$ shows that every such $\mu$ has infinite energy. Thus $\Clog(K_{a_j})=0$.

Now fix $\lambda_0\in\D\setminus\overline Z^{\,\D}$ and take a compact disk neighborhood $U$ of $\lambda_0$ disjoint from the relative closure. For $d=\min\{1,\operatorname{dist}(U,Z)\}/8>0$ every multiplier has modulus at least $d$ on $U$. Thus $|p_n(\lambda)|\ge d^n$ there, and the same first-difference estimate gives finite Bernoulli energy. For codes first differing at $n$, the distance at $\lambda_0$ is at most $Cq^n$ since $b_n\le q^n$, and the distance at $\lambda\in U$ is at least $c_qd^n$. Taking $\beta\ge1$ with $q^\beta\le d$ gives the lower H\"older bound in Proposition~\ref{prop:criterion}, hence continuity at $\lambda_0$. Capacity is continuous at the points of $Z$ by nonnegativity and upper semicontinuity. Each point of $A$ is a limit of points in $Z$ and has positive capacity by \eqref{eq:logbaseenergy}. This proves both assertions about the parameter sets.

To extend the motion to $\CC^2$, let $B$ be the image of $\Omega$ under $\omega\mapsto\sum_{n\ge1}\omega_n b_n$. This continuous bijection from a compact space onto $B\subset\R$ is a homeomorphism. Its inverse gives continuous digit functions $e_n:B\to\{0,1\}$. Define $E:C(B)\to C_b(\R)$ by affine interpolation across the bounded gaps of $B$. Outside the convex hull of $B$, interpolate from each endpoint value to zero at a fixed exterior point and continue by zero. The interpolation coefficients are nonnegative and sum to at most one, so $\|E\|=1$. With
\[
g_\lambda(t)=\sum_{n\ge1}p_n(\lambda)(Ee_n)(t),
\]
the bound $|p_n(\lambda)|\le q^n$ gives uniform convergence on $\D\times\R$. Thus $g_\lambda(t)$ is jointly continuous and holomorphic in $\lambda$ for each fixed $t$. On $B$ it recovers the first coordinate of \eqref{eq:logcoding}. Set
\[
F_\lambda(z,w)=\bigl(z+g_\lambda(\operatorname{Re}w)
                         -g_0(\operatorname{Re}w),\,w\bigr).
\]
The second coordinate is fixed, so subtracting the same increment gives the inverse. Hence $F_0$ is the identity and $F_\lambda(X_0(\omega))=X_\lambda(\omega)$ for every code.
\end{proof}

\begin{corollary}\label{cor:prescribedclosed}
A relatively closed set $A\subset\D$ is the discontinuity set of a logarithmic capacity function as in Theorem~\ref{thm:logjump} if and only if $A$ has empty interior.
\end{corollary}
\begin{proof}
For necessity, let $f(\lambda)=\Clog(F_\lambda(K))$. This is a finite nonnegative upper semicontinuous function. Given a nonempty open $U\subset\D$ and $\varepsilon>0$, the open subset $\{x\in U:f(x)<\inf_U f+\varepsilon\}$ is nonempty and the oscillation of $f$ there is at most $\varepsilon$. For each $n\ge1$ the union of open sets of oscillation at most $1/n$ is therefore dense in $\D$. By the Baire category theorem their intersection is dense, and $f$ is continuous at each point of the intersection. Its discontinuity set has empty interior.

Conversely, suppose $A$ is relatively closed and has empty interior. For $A=\varnothing$ apply the theorem to $a_j=1-1/(j+1)$, whose only limit point lies on the boundary of $\D$. Otherwise, for each $k\ge2$ take a finite $1/k$-net in the compact set $A\cap\{|\lambda|\le1-1/k\}$, omitting empty stages. Within distance $1/k$ of each net point choose a point of $\D\setminus(A\cup\{0\})$, distinct from all previous choices. This is possible because $\D\setminus A$ is open and dense. Each point of $A$ is approached by these choices, while a compact neighborhood disjoint from $A$ and at positive distance from it meets only finitely many stages. The chosen set $Z$ is therefore discrete and its relative accumulation set is exactly $A$. Apply Theorem~\ref{thm:logjump}.
\end{proof}
For example, take $A=C\times[-1/4,1/4]\subset\D$, where $C\subset[-1/4,1/4]$ is a compact nowhere dense set of positive length. The discontinuity set then has positive planar area.

\begin{corollary}\label{cor:positivejump}
For every nonempty relatively closed nowhere dense $A\subset\D$, a compact set can be chosen whose images all have Hausdorff dimension $2m$ and capacity bounded away from zero, and whose capacity is discontinuous precisely on $A$.
\end{corollary}
\begin{proof}
Use $Z,K,F$ from the preceding construction. Place a closed ball $D_*$ sufficiently far away in the real part of the second coordinate, where the motion is the identity. Its distance from every $F_\lambda(K)$ is bounded below by a positive constant. By scaling, choose its radius so that
\[
0<\Clog(D_*)<\inf_{\lambda\in A}\Clog(F_\lambda(K)).
\]
Set $L=K\cup D_*$. At a point of $Z$, a finite-energy probability on $F_\lambda(L)$ cannot charge the polar component: adding a constant makes the kernel nonnegative on the union, and normalizing the restriction would give a finite-energy probability on that component. Hence $\Clog(F_\lambda(L))=\Clog(D_*)$ on $Z$. This is a global lower bound and yields continuity there by upper semicontinuity. On $A$ the strict uniform gap gives discontinuity. Outside $\overline Z^{\,\D}$ the lower H\"older bound extends to $L$: it holds on the moving component by the proof above, on the fixed ball by boundedness, and across the two components by uniform separation and bounded diameter. Proposition~\ref{prop:criterion} gives continuity there. Every image contains $D_*$ and thus has full Hausdorff dimension.
\end{proof}

\subsection{Energy criteria and Riesz capacity}

A lower bound on distances controls the singularity of the transported energy kernel. The following criterion requires only joint continuity of the family; the parameter space $T$ may be any metric space.

\begin{proposition}\label{prop:criterion}
Let $K$ be a nonempty compact metric space and $F:T\times K\to\R^d$ a jointly continuous family of injections. Fix $t_0\in T$ and write $K_t=F_t(K)$.
\begin{enumerate}
\item If, for all $t$ near $t_0$ and all $x,y\in K$,
\begin{equation}\label{eq:holder}
 |F_t(x)-F_t(y)|\ge c|F_{t_0}(x)-F_{t_0}(y)|^\beta
 \quad(c>0,\ 1\le\beta<\infty),
\end{equation}
then $\Clog(K_t)\to\Clog(K_{t_0})$ as $t\to t_0$.
\item If \eqref{eq:holder} holds with $\beta=1$, then $\Rcap_s(K_t)\to\Rcap_s(K_{t_0})$ for $0<s<d$.
\end{enumerate}
Both conclusions include the case of zero capacity at $t_0$.
\end{proposition}
\begin{proof}
Joint continuity gives $\sup_{x\in K}|F_t(x)-F_{t_0}(x)|\to0$ as $t\to t_0$, hence Hausdorff convergence $K_t\to K_{t_0}$; by the lower semicontinuity of singular energies \cite[Ch.~II]{Landkof}, this yields
\[
 \Vlog(K_{t_0})\le\liminf_t\Vlog(K_t),\qquad
 V_s(K_{t_0})\le\liminf_t V_s(K_t).
\]
If the capacity at $t_0$ vanishes, these inequalities and nonnegativity already give the conclusion, so assume it is positive.

Let $\mu_0$ be a finite-energy equilibrium measure on $K_{t_0}$ and set $\nu=(F_{t_0}^{-1})_*\mu_0$, $\mu_t=(F_t)_*\nu$. Then $\mu_t$ is admissible on $K_t$, so $\Vlog(K_t)\le I_\nu(t)$, where $I_\nu(t)$ is the energy of $\mu_t$, given by the pushforward formula
\[
 I_\nu(t)=\iint\log\frac1{|F_t(x)-F_t(y)|}\,d\nu(x)d\nu(y).
\] Finite energy of $\mu_0$ makes $\nu$ nonatomic, so the diagonal is $\nu\times\nu$-null and the kernels converge pointwise off it. The lower bound \eqref{eq:holder} gives
\[
 \log^+\frac1{|F_t(x)-F_t(y)|}
 \le\log^+\frac1c+\beta\log^+\frac1{|F_{t_0}(x)-F_{t_0}(y)|},
\]
whose right side is $\nu\times\nu$-integrable because the base energy is finite and the negative parts are uniformly bounded on a bounded ball. Dominated convergence now gives $I_\nu(t)\to I_\nu(t_0)=\Vlog(K_{t_0})$, whence $\limsup_t\Vlog(K_t)\le\Vlog(K_{t_0})$ and the two inequalities combine. For the Riesz kernel with $\beta=1$ the same argument applies to $|F_t(x)-F_t(y)|^{-s}\le c^{-s}|F_{t_0}(x)-F_{t_0}(y)|^{-s}$. The logarithmic argument is the energy-transport proof of \cite[Theorem 1.3]{RYA}; the Riesz case uses the same variational principle.
\end{proof}

\begin{remark}\label{rem:riesz}
Under \eqref{eq:holder}, a logarithmic kernel is bounded by a constant plus $\beta$ times the base logarithmic kernel. A Riesz kernel of order $s$ is instead bounded by a multiple of the base kernel of order $s\beta$. Finite $s$-energy need not give finite $s\beta$-energy. This is the obstruction to using the same proof with $\beta>1$.
\end{remark}

Applying the planar $\lambda$-lemma in each coordinate gives the required distance bound for product motions.

\begin{proposition}[Logarithmic continuity for product motions]\label{prop:product}
Let $A_1,\dots,A_m\subset\CC$ be compact, and for each $j$ let $f^j$ be a holomorphic motion of $\widehat\CC$ fixing $\infty$. Define the product motion $F:\D\times\CC^m\to\CC^m$ by
\[
 F_\lambda(z_1,\dots,z_m)=\bigl(f^1_\lambda(z_1),\dots,f^m_\lambda(z_m)\bigr).
\]
Then for every compact $K\subset A_1\times\cdots\times A_m$, the function $\lambda\mapsto\Clog(F_\lambda(K))$ is continuous on $\D$, and its logarithm is subharmonic.
\end{proposition}

\begin{proof}
By the $\lambda$-lemma each $f^j_\lambda$ is quasiconformal, with dilatation bounded on compact subsets of $\D$. Re-basing at $\lambda_0$ (replacing $f^j_\lambda$ by $f^j_\lambda\circ(f^j_{\lambda_0})^{-1}$), the inverse maps are H\"older, so for $\lambda$ near $\lambda_0$ there are $c_j>0$ and $\beta_j\ge1$ with
\[
 |f^j_\lambda(z)-f^j_\lambda(w)|\ge c_j|f^j_{\lambda_0}(z)-f^j_{\lambda_0}(w)|^{\beta_j}
\qquad(z,w\in A_j).
\]
Put $\beta=\max_j\beta_j$ and $a_j=|f^j_{\lambda_0}(z_j)-f^j_{\lambda_0}(w_j)|$. Since the $A_j$ are bounded, $a_j^{\beta_j}\ge c\,a_j^{\beta}$ for a constant $c>0$, so
\[
 |F_\lambda(z)-F_\lambda(w)|^2=\sum_j |f^j_\lambda(z_j)-f^j_\lambda(w_j)|^2
 \ge c^2\sum_j a_j^{2\beta}
 \ge c^2 m^{1-\beta}\Bigl(\sum_j a_j^2\Bigr)^{\beta}
\]
\[
 =c^2 m^{1-\beta}\,|F_{\lambda_0}(z)-F_{\lambda_0}(w)|^{2\beta},
\]
which is \eqref{eq:holder} for $F$. Proposition~\ref{prop:criterion} gives the continuity; subharmonicity of $\log\Clog$ is \cite[Theorem 4.1]{P23}, and holds for every holomorphic motion in $\CC^m$.
\end{proof}

\begin{remark}\label{rem:bilip}
A locally uniform lower H\"older estimate survives fixed bi-Lipschitz changes of coordinates. More generally, if $F_t=\Psi_t\circ H_t$, the maps $\Psi_t$ and their inverses have locally uniform Lipschitz constants, and $H_t$ satisfies \eqref{eq:holder} relative to $H_{t_0}$, then $F_t$ satisfies the same type of estimate relative to $F_{t_0}$. Proposition~\ref{prop:criterion} applies. Mere comparability $\Clog(\Psi(E))\asymp\Clog(E)$ would not by itself imply continuity.
\end{remark}

\begin{remark}\label{rem:abr}
For spatially $C^1$ families of diffeomorphisms, locally uniform bounds for the derivatives of the inverse maps on a common convex neighborhood of the image sets give \eqref{eq:holder} with $\beta=1$. Joint continuity of the maps alone does not give such derivative bounds. Theorem~\ref{thm:logjump} shows that a continuity statement for general higher-dimensional motions needs an additional hypothesis.
\end{remark}

\begin{remark}\label{rem:noholder}
A simple shear illustrates why lower H\"older bounds can fail. Choose a bounded continuous real function $g$ on $\CC$ with $g(0)=0$ and $g(w)=1/\log(1/|w|)$ for $0<|w|$ sufficiently small, and set
\[
G_\lambda(z,w)=(z+\lambda g(w),w).
\]
Fix a nonzero $\lambda$ and take $x_w=(-\lambda g(w),w)$, $y=(0,0)$ in a fixed compact bidisk. Then $|G_\lambda(x_w)-G_\lambda(y)|=|w|$ and $|x_w-y|\ge|\lambda|g(w)$. For every finite $\beta\ge1$,
\[
\frac{|G_\lambda(x_w)-G_\lambda(y)|}{|x_w-y|^\beta}
\le\frac{|w|\log^\beta(1/|w|)}{|\lambda|^\beta}\longrightarrow0.
\]
Thus no positive lower H\"older constant exists on that bidisk.
\end{remark}

\begin{remark}\label{rem:shear-nojump}
The points used in Remark~\ref{rem:noholder} allow cancellation in the first coordinate. On the set $K=\{(0,w):|w|\le1\}$ there is no such cancellation: for $x=(0,w_1)$, $y=(0,w_2)$,
\[
 |G_\lambda(x)-G_\lambda(y)|^2=|\lambda|^2|g(w_1)-g(w_2)|^2+|w_1-w_2|^2
 \ge|w_1-w_2|^2=|x-y|^2,
\]
so $G_\lambda$ \emph{expands} $K$, and consequently $\Clog(G_\lambda(K))\ge\Clog(K)$ for every $\lambda$. Since $g$ is bounded, $G_\lambda(K)\to K$ in the Hausdorff distance, and the upper semicontinuity of the logarithmic capacity gives $\Clog(K)\ge\limsup_{\lambda\to0}\Clog(G_\lambda(K))$; hence $\Clog(G_\lambda(K))\to\Clog(K)$. The shear therefore preserves continuity at zero on this set, despite the failure of a lower H\"older bound on the ambient bidisk.
\end{remark}

For Riesz capacity, a lower Lipschitz bound can be replaced by an integrability assumption on measures whose energies approach the minimum.

\begin{proposition}[Energy approximation criterion]\label{prop:energyapprox}
In the setting of Proposition~\ref{prop:criterion}, fix $0<s<d$ and assume $\Rcap_s(K_{t_0})>0$. Suppose that for every $\varepsilon>0$ there is a probability measure $\nu_\varepsilon$ on the label space $K$ such that
\[
I_s((F_{t_0})_*\nu_\varepsilon)\le V_s(K_{t_0})+\varepsilon,
\]
and the kernels $|F_t(x)-F_t(y)|^{-s}$ are uniformly integrable with respect to $\nu_\varepsilon\otimes\nu_\varepsilon$ as $t\to t_0$. Then $\Rcap_s(K_t)\to\Rcap_s(K_{t_0})$.
In particular, under \eqref{eq:holder}, it suffices that these near-minimizing measures have finite $s\beta$-energy at $t_0$.
\end{proposition}
\begin{proof}
Finite base energy makes each $\nu_\varepsilon$ nonatomic. Joint continuity gives convergence of the kernels off the diagonal, so uniform integrability gives convergence of their integrals. Therefore
\[
\limsup_{t\to t_0}V_s(K_t)\le I_s((F_{t_0})_*\nu_\varepsilon)
\le V_s(K_{t_0})+\varepsilon.
\]
Let $\varepsilon\downarrow0$ and use lower semicontinuity of minimum energy. For the last assertion, \eqref{eq:holder} bounds the transported kernel by $c^{-s}|F_{t_0}(x)-F_{t_0}(y)|^{-s\beta}$.
\end{proof}

Ahlfors regularity gives a geometric condition under which the energy approximation hypothesis holds. A compact set $E\subset\R^d$ of positive diameter is called $q$-Ahlfors regular if it supports a finite Borel measure $\sigma$ and constants $0<c\le C<\infty$ such that
\begin{equation}\label{eq:ahlfors}
c r^q\le\sigma(B(x,r))\le C r^q
\qquad(x\in E,\ 0<r\le\diam E).
\end{equation}
Here $0<q\le d$ and $\supp\sigma=E$.

The approximation argument only needs relative control of ball masses. Suppose more generally that a finite measure $\sigma$ with support $E$ satisfies
\begin{equation}\label{eq:relativegrowth}
\begin{aligned}
\sigma(B(x,2r))&\le D_0\sigma(B(x,r)) &&(x\in E,\ r>0),\\
\frac{\sigma(B(x,r))}{\sigma(B(x,R))}&\le A\left(\frac rR\right)^q
&&(x\in E,\ 0<r\le R\le\diam E).
\end{aligned}
\end{equation}
Every $q$-Ahlfors regular set admits such a measure. The converse need not hold.

\begin{lemma}[Approximation of finite-energy measures]\label{lem:regularapprox}
Let $E$ have positive diameter and support a measure satisfying \eqref{eq:relativegrowth}, and let $0<s<q$. Every probability measure $\mu$ on $E$ with finite $s$-energy admits probability measures $\mu_\varepsilon$ with bounded densities relative to $\sigma$ such that
\[
I_s(\mu_\varepsilon)\longrightarrow I_s(\mu),\qquad
I_t(\mu_\varepsilon)<\infty\quad(0<t<q).
\]
\end{lemma}
\begin{proof}
For $0<\varepsilon<\diam E/16$, define
\[
P_\varepsilon(x,du)=\frac{\mathbf1_{B(x,\varepsilon)}(u)}{\sigma(B(x,\varepsilon))}\,d\sigma(u),
\qquad \mu_\varepsilon=\int_E P_\varepsilon(x,\cdot)\,d\mu(x).
\]
Compactness and full support give $\inf_{x\in E}\sigma(B(x,\varepsilon))>0$: take a finite cover by balls of radius $\varepsilon/4$ centered on $E$, and use the least of their positive masses. Thus $\mu_\varepsilon$ has bounded density. The relative estimate with $R=\diam E$ gives a uniform upper bound $\sigma(B(x,r))\le C r^q$, so these densities have finite $t$-energy for $t<q$. More locally, integration over dyadic annuli gives
\begin{equation}\label{eq:regularpotential}
\int_{B(u,R)}|u-v|^{-t}\,d\sigma(v)
\le C_t R^{-t}\sigma(B(u,R))\qquad(0<t<q).
\end{equation}
Here $u\in E$ and $0<R\le\diam E$.

Let $K_\varepsilon(x,y)$ be the average of $|u-v|^{-s}$ against
$P_\varepsilon(x,du)P_\varepsilon(y,dv)$. It converges to $|x-y|^{-s}$ for $x\ne y$. If $|x-y|\ge4\varepsilon$, then $K_\varepsilon(x,y)\le2^s|x-y|^{-s}$. Otherwise, for $u\in B(x,\varepsilon)$,
\[
B(y,\varepsilon)\subset B(u,6\varepsilon),\qquad
\sigma(B(u,6\varepsilon))\le\sigma(B(y,12\varepsilon))
\le D_0^4\sigma(B(y,\varepsilon)).
\]
Using \eqref{eq:regularpotential} in the inner integral gives
$K_\varepsilon(x,y)\le C\varepsilon^{-s}\le C4^s|x-y|^{-s}$.
The constants are independent of $\varepsilon$. Finite energy makes $\mu$ nonatomic, so dominated convergence against $\mu\otimes\mu$ proves the assertion.
\end{proof}

\begin{proposition}[Continuity at a regular set]\label{prop:regularcontinuity}
In the setting of Proposition~\ref{prop:criterion}, suppose $K_{t_0}$ supports a measure satisfying \eqref{eq:relativegrowth} and \eqref{eq:holder} holds with exponent $\beta\ge1$. If $0<s<q/\beta$, then
\[
\Rcap_s(K_t)\longrightarrow\Rcap_s(K_{t_0})\qquad(t\to t_0).
\]
If, in addition, $K_{t_0}$ is $q$-Ahlfors regular, then for $q\le s<d$ the same conclusion holds without \eqref{eq:holder}, and the limiting capacity is zero.
\end{proposition}
\begin{proof}
Suppose first that $s\beta<q$. Since $s<q$, normalizing $\sigma$ gives a probability measure of finite $s$-energy. Thus $\Rcap_s(K_{t_0})>0$. Apply Lemma~\ref{lem:regularapprox} to an $s$-equilibrium measure on $K_{t_0}$. Its approximants have energies tending to $V_s(K_{t_0})$ and finite $s\beta$-energy. Pulling them back to the label space and applying Proposition~\ref{prop:energyapprox} proves continuity.

For the second assertion, \eqref{eq:ahlfors} gives a cover of $K_{t_0}$ by at most $C_0r^{-q}$ balls of radius $r$, for all sufficiently small $r$. Indeed, take a maximal $r$-separated set and use the disjoint balls of radius $r/3$ and the lower mass bound. Partition $K_{t_0}$ into Borel subsets of these covering balls. For every probability measure $\mu$ on $K_{t_0}$, Cauchy--Schwarz gives
\[
(\mu\otimes\mu)\{|x-y|\le2r\}\ge C_0^{-1}r^q.
\]
The layer-cake formula yields $I_s(\mu)=\infty$ when $s\ge q$. Hence $\Rcap_s(K_{t_0})=0$, and upper semicontinuity of capacity under Hausdorff convergence gives the conclusion.
\end{proof}

\begin{corollary}[Planar motions at a regular parameter]\label{cor:regularmotion}
Let $h$ be a holomorphic motion of $\widehat\CC$ fixing infinity, and let $K\subset\CC$ be compact. If $h_{\lambda_0}(K)$ is $q$-Ahlfors regular for some $0<q\le2$, then, for every $0<s<2$,
\[
\Rcap_s(h_\lambda(K))\longrightarrow
\Rcap_s(h_{\lambda_0}(K))\qquad(\lambda\to\lambda_0).
\]
The limiting capacity is positive for $s<q$ and zero for $s\ge q$.
\end{corollary}
\begin{proof}
Rebase the motion at $\lambda_0$. The quasiconformal dilatations tend to one as $\lambda\to\lambda_0$. For each fixed $\beta>1$, the inverse H\"older estimates therefore give \eqref{eq:holder} on a neighborhood of $\lambda_0$, with a constant uniform in the parameter; see \cite[Ch.~12]{AIM}. If $s<q$, choose $1<\beta<q/s$ and apply Proposition~\ref{prop:regularcontinuity}. If $s\ge q$, use its second assertion.
\end{proof}

Regularity can also be imposed only on sets carrying nearly all the equilibrium mass.

\begin{corollary}[Regular subsets carrying equilibrium mass]\label{cor:regularsupport}
Assume \eqref{eq:holder}, and let $\mu$ be an $s$-equilibrium measure on $E=K_{t_0}$ with $I_s(\mu)<\infty$. Suppose there are compact sets $E_j\subset E$ such that $\mu(E_j)\to1$ and each $E_j$ supports a measure satisfying \eqref{eq:relativegrowth} with an exponent $q_j>s\beta$. The constants may depend on $j$. Then $\Rcap_s(K_t)\to\Rcap_s(E)$.
\end{corollary}
\begin{proof}
Discard any terms with $\mu(E_j)=0$, and normalize the restrictions of $\mu$ to $E_j$. Their $s$-energies tend to $I_s(\mu)$: the omitted subsets of $E\times E$ have $\mu\otimes\mu$-measure tending to zero, and $|x-y|^{-s}$ is integrable against that measure. Lemma~\ref{lem:regularapprox} on each $E_j$ gives arbitrarily close energy approximants with finite $s\beta$-energy. Proposition~\ref{prop:energyapprox} applies.
\end{proof}

For example, let $E$ be the union of a closed planar disk and a nondegenerate line segment at positive distance from the disk. This set is not Ahlfors regular of any single dimension. The sum of area on the disk and length on the segment satisfies \eqref{eq:relativegrowth} with $q=1$: at scales below their separation the estimates hold on each component, and the remaining bounded range of scales is absorbed in the constants. For $0<s<1$, Proposition~\ref{prop:regularcontinuity} therefore gives continuity under planar holomorphic motions. For $1\le s<2$, the segment has zero $s$-capacity, so every finite-energy measure on $E$ is carried by the disk. Corollary~\ref{cor:regularsupport}, applied to the disk with exponent two and a lower H\"older exponent sufficiently close to one, gives continuity as well.

To obtain a rate, the integrability must be uniform for the equilibrium measures at both parameters. The following estimate makes this additional requirement explicit. It applies to continuous deformations, without parameter holomorphy.

\begin{proposition}[A quantitative continuity estimate]\label{prop:modulus}
Let $E\subset\R^d$ be compact with $\diam E\le1$, and let $F_t:E\to\R^d$ be continuous injections, with $F_0=\mathrm{id}$. Suppose, uniformly in the parameters under consideration,
\[
|F_t(x)-F_t(y)|\ge c|x-y|^\beta,\qquad
0<c\le1,\quad\beta\ge1,
\]
and the image diameters are at most $D_*$. Put
$\delta_t=\sup_{x\in E}|F_t(x)-x|$ and assume $0\le\delta_t\le1$.
Fix $0<s<d$. Suppose the $s$-equilibrium measures on $E$ and $F_t(E)$ pull back to probabilities $\mu_0,\mu_t$ on $E$ satisfying
\begin{equation}\label{eq:uniformhigherenergy}
I_q(\mu_0)+I_q(\mu_t)\le M\qquad\text{for some }s\beta<q<d.
\end{equation}
Then, with $\alpha=\min\{1,q/\beta-s\}$,
\begin{equation}\label{eq:capacitymodulus}
|\Rcap_s(F_t(E))-\Rcap_s(E)|\le C M D_*^{2s}\delta_t^\alpha,
\end{equation}
where $C$ depends only on $s,c,\beta,q$.
\end{proposition}
\begin{proof}
For $x\ne y$, put $r=|x-y|$, $a=|F_t(x)-F_t(y)|$ and $b=r$. Both $a,b$ are at least $c r^\beta$, and $|a-b|\le2\delta_t$. Positivity and the mean value theorem give
\[
|a^{-s}-b^{-s}|\le
\min\{c^{-s}r^{-s\beta},\,2s c^{-s-1}\delta_t r^{-\beta(s+1)}\}.
\]
Using $\min\{u,v\}\le u^{1-\alpha}v^\alpha$ and $r\le1$ yields
\[
|a^{-s}-b^{-s}|\le C\delta_t^\alpha r^{-\beta(s+\alpha)}
\le C\delta_t^\alpha r^{-q}.
\]
The diagonal is null by \eqref{eq:uniformhigherenergy}. Integrate first against $\mu_0^2$ and then against $\mu_t^2$, and use each transported equilibrium measure as a competitor at the other parameter. This gives
$|V_s(F_t(E))-V_s(E)|\le CM\delta_t^\alpha$.
Since both minimum energies are at least $D_*^{-s}$, taking reciprocals proves \eqref{eq:capacitymodulus}.
\end{proof}

A uniform ball estimate $\mu_t(B(x,r))\le A r^Q$ with $Q>s\beta$ implies \eqref{eq:uniformhigherenergy} for every $s\beta<q<Q$, by the layer-cake formula. This is a condition on the pulled-back equilibrium measures, not merely on a reference measure witnessing regularity of $E$. In particular, the preceding qualitative continuity results do not by themselves give the rate \eqref{eq:capacitymodulus}. If $\delta_t\le L|t|^\eta$, that estimate gives a parameter modulus of order $|t|^{\eta\alpha}$.

Corollary~\ref{cor:regularmotion} applies in particular to the circle when $0<s<1$. Proposition~\ref{prop:riesz} also treats the endpoint and larger exponents. By contrast, Hausdorff dimension alone gives no approximation lemma of this kind.

We first construct a moving Cantor set and compute its dimension and capacity at every parameter. Adjoining a stationary disk will then give Theorem~\ref{thm:rieszjump}.

Fix $0<s<2$. Choose an integer $M\ge2$ so large that, with
\[
\mathcal A=\{0,\ldots,M-1\}+i\{0,\ldots,M-1\},\quad B=M^2,
\quad D=\sqrt2(M-1),\quad r=B^{-1/s},
\]
we have $r(1+D)<1$. This is possible because $s<2$. Distinct digits in $\mathcal A$ are separated by at least one and their distances are at most $D$. Choose $p>1/s$, then $\eta>0$ small and an integer $L$ large enough that
\[
q=r e^\eta\left(1+\frac1{L+1}\right)^p<\frac1{1+D}.
\]
For $\omega\in\Omega=\mathcal A^{\mathbb N}$ put
\[
a_n(\lambda)=r^n\left(\frac{n+L}{L}\right)^p e^{-\eta n\lambda},
\qquad Y_\lambda(\omega)=\sum_{n\ge1}\omega_na_n(\lambda).
\]
The ratio of successive coefficient moduli is at most $q$ on $\D$. Uniform convergence gives joint continuity and parameter holomorphy. For codes first differing at $n$,
\begin{equation}\label{eq:rieszcoding}
|Y_\lambda(\omega)-Y_\lambda(\omega')|\ge c_q|a_n(\lambda)|,
\qquad c_q=1-\frac{Dq}{1-q}>0.
\end{equation}
Thus $E_\lambda=Y_\lambda(\Omega)$ is a holomorphic motion of $E=E_0$.

\begin{proposition}[The positivity region of the Riesz construction]\label{prop:rieszphase}
Use $B,r,p,L,\eta,q$ and $E_\lambda$ from the construction above, and set
\[
\ell_\lambda=\log(1/r)+\eta\operatorname{Re}\lambda,
\qquad d_\lambda=\frac{\log B}{\ell_\lambda},\qquad C_q=\frac{D}{1-q}.
\]
Then $\dim_H E_\lambda=d_\lambda$. For every $0<u<2$, put
\[
S_u(\lambda)=\sum_{n\ge1}B^{-n}|a_n(\lambda)|^{-u}.
\]
With infinite values allowed, the minimum energy satisfies
\begin{equation}\label{eq:treeenergy}
C_q^{-u}(B-1)S_u(\lambda)\le V_u(E_\lambda)
\le c_q^{-u}(B-1)S_u(\lambda).
\end{equation}
Consequently
\begin{equation}\label{eq:rieszphase}
\Rcap_u(E_\lambda)>0
\quad\Longleftrightarrow\quad
u<d_\lambda\ \text{ or }\ (u=d_\lambda\text{ and }pu>1).
\end{equation}
In particular, $\Rcap_s(E_\lambda)>0$ precisely when $\operatorname{Re}\lambda\le0$. At each $\lambda_0\in\D$ with $\operatorname{Re}\lambda_0=0$, this capacity is continuous relative to the closed left half-disk and discontinuous on $\D$.
\end{proposition}
\begin{proof}
For two distinct codes first differing at digit $n$, the lower estimate in \eqref{eq:rieszcoding} and the triangle inequality give
\[
c_q|a_n(\lambda)|\le |Y_\lambda(\omega)-Y_\lambda(\omega')|
\le C_q|a_n(\lambda)|.
\]
Fix $u>0$, write $w_n=|a_n(\lambda)|^{-u}$, and assign the value $+\infty$ to the diagonal of the kernel $w_{n(\omega,\omega')}$. The sequence $w_n$ increases to infinity. If $[\tau]$ denotes a cylinder of length $k$, Tonelli's theorem gives, for any probability $\rho$ on $\Omega$,
\[
\iint w_{n(\omega,\omega')}\,d\rho(\omega)d\rho(\omega')
=w_1+\sum_{k\ge1}(w_{k+1}-w_k)
       \sum_{|\tau|=k}\rho([\tau])^2.
\]
Cauchy--Schwarz bounds the inner sum below by $B^{-k}$. The uniform product probability attains equality for every $k$; its first differing digit has probability $(B-1)B^{-n}$. Thus the minimum tree energy is $(B-1)\sum_{n\ge1}B^{-n}w_n$, including when the series diverges. The coding map is a homeomorphism onto $E_\lambda$, so comparison of kernels proves \eqref{eq:treeenergy} for all probabilities on $E_\lambda$.

Now
\[
S_u(\lambda)=\sum_{n\ge1}
e^{-n(\log B-u\ell_\lambda)}
\left(\frac{n+L}{L}\right)^{-pu}.
\]
The geometric-series test and, at equality, the $p$-series test prove \eqref{eq:rieszphase}. Since $r e^\eta<1/(1+D)<1/M$, one has $0<d_\lambda<2$. The $B^n$ cylinders of length $n$ have diameter at most $Dq|a_n(\lambda)|/(1-q)$. For $u>d_\lambda$, $B^n|a_n(\lambda)|^u\to0$ exponentially up to a polynomial factor, so $\dim_H E_\lambda\le d_\lambda$. Finite $u$-energy for every $0<u<d_\lambda$ gives the reverse dimension inequality by Frostman's theorem. Since $\log B=s\log(1/r)$ and $ps>1$, the asserted $s$-capacity positivity region follows.

To prove the relative continuity, fix $\operatorname{Re}\lambda_0=0$ and pull an $s$-equilibrium probability on $E_{\lambda_0}$ back to $\Omega$. If $\operatorname{Re}\lambda\le0$, then $|a_n(\lambda)|\ge|a_n(\lambda_0)|$ for all $n$, whence
\[
|Y_\lambda(\omega)-Y_\lambda(\omega')|
\ge(c_q/C_q)|Y_{\lambda_0}(\omega)-Y_{\lambda_0}(\omega')|.
\]
Dominated convergence therefore applies to its transported energy as $\lambda\to\lambda_0$ within the closed left half-disk. This proves lower semicontinuity of capacity there; upper semicontinuity follows from Hausdorff convergence. Capacity vanishes on the right half-disk and is positive at $\lambda_0$, so it is discontinuous at that point in $\D$.
\end{proof}

\begin{proof}[Proof of Theorem~\ref{thm:rieszjump}]
By Proposition~\ref{prop:rieszphase}, $c_0:=\Rcap_s(E)>0$, while $\Rcap_s(E_t)=0$ for every real $0<t<1$.
The sets $E_\lambda$ lie in a fixed disk. Choose a closed disk $D_*$ disjoint from that disk, with radius small enough that
\[
0<c_*:=\Rcap_s(D_*)<c_0.
\]
This is possible by \eqref{eq:scaling}; a disk has positive finite $s$-capacity for $s<2$. Move $E$ by the above motion, keep $D_*$ and infinity fixed, and apply S\l{}odkowski's extension theorem \cite{Slodkowski}. Denote the resulting motion of $\widehat\CC$ by $h$, and set $L=E\cup D_*$. Then $h_\lambda(L)=E_\lambda\cup D_*$ has dimension two for every $\lambda$.

For $t>0$, every finite-energy probability measure on $E_t\cup D_*$ gives zero mass to $E_t$: otherwise its normalized restriction to $E_t$ would have finite energy, because the Riesz kernel is nonnegative. It follows that
\[
\Rcap_s(h_t(L))=c_*<c_0\le\Rcap_s(L),\qquad 0<t<1.
\]
This proves the asserted discontinuity.
\end{proof}

\begin{remark}\label{rem:actuv}
The capacities $\dot C_{\alpha,p}$ in \cite[Theorem 1.1]{ACTUV} belong to nonlinear potential theory. In the plane the energy capacity $\Rcap_s$ agrees, up to a normalization factor, with $\dot C_{1-s/2,2}$. Under a quasiconformal map the theorem changes both indices: with target indices $(\beta,q)$, it uses $t'=2-\beta q$, $t'=2Kt/(2+(K-1)t)$, $p=1+Kt(q-1)/t'$ and $2-\alpha p=t$. Thus even $q=2$ does not in general give $p=2$. The result supplies quantitative distortion bounds, not continuity of a fixed-index capacity as the map tends to the identity. Theorem~\ref{thm:rieszjump} shows why a dimension-only inference from these estimates is invalid.
\end{remark}

\subsection{Harmonic capacities and product constructions}

We use the following consequence of the Mattila--Paramonov product theorem \cite[Theorem 3.1]{MP}. The planar comparisons follow from the positive-measure characterizations in \cite{T03,T04}; see also \cite[Introduction]{CPV} for continuous analytic capacity.

\begin{proposition}\label{prop:products}
Let $d\ge3$, $Q=[0,1]^{d-2}$ and $R>0$. There are constants $A_{d,R},B_{d,R}>0$ such that every compact $E\subset\overline B_{\CC}(0,R)$ satisfies
\begin{equation}\label{eq:product}
 A_{d,R}\,\gamma(E)\le\kappa_d(E\times Q)\le B_{d,R}\,\gamma(E),
 \qquad
 A_{d,R}\,\alpha(E)\le\kappa_d^c(E\times Q)\le B_{d,R}\,\alpha(E).
\end{equation}
\end{proposition}
\begin{proof}
The comparison $\kappa_2\asymp\gamma$ is classical. If $u$ is admissible for $\kappa_2$, then $u_x-iu_y$ is a bounded holomorphic function off $E$ whose coefficient of $1/z$ at infinity is $\langle\Delta u,1\rangle/2\pi$, so $\kappa_2\le2\pi\gamma$ and $\kappa_2^c\le2\pi\alpha$. Conversely, the positive-measure descriptions $\gamma\asymp\gamma_+$ and $\alpha\asymp\alpha_+$ \cite{T03}, \cite[Theorem 1.4]{T04} supply measures whose Cauchy transforms are bounded, respectively continuous and bounded, with norm at most one; the logarithmic potential of such a measure has complex gradient equal to its Cauchy transform, hence is a locally Lipschitz, respectively $C^1$, admissible function. This gives the reverse inequalities for $\kappa_2$ and $\kappa_2^c$.

For the ascent in dimension, Mattila and Paramonov \cite[Theorem 3.1]{MP} prove that for $A\subset B_{\R^n}(0,r)$ and $\delta>0$,
\[
 \frac{c_n\delta}{\max\{1,(r/\delta)^2\}}\,\kappa_n(A)\le\kappa_{n+1}(A\times[0,\delta])
 \le C_n\max\{\delta,r\}\,\kappa_n(A),
\]
and the same inequalities hold for $\kappa_n^c$. Starting from $\kappa_2\asymp\gamma$ and iterating with $\delta=1$, and increasing the containing radius at each of the $d-2$ steps, yields \eqref{eq:product}.
\end{proof}

\begin{proof}[Proof of Theorem~\ref{thm:main}]
The construction uses two separated planar pieces: one produces a downward jump in analytic capacity along a sequence, the other an upward jump in continuous analytic capacity at every nonzero parameter. The second is made small enough not to destroy the first, and the product comparison transfers both effects to higher dimension.

Put $d=2m$ and $Q=[0,1]^{d-2}$. By \cite[Theorem 1.3 and Proposition 1.5]{Y25} there are a planar holomorphic motion $h$ fixing infinity, a compact $E\subset\T$ with $\HH^1(E)>0$ and nonzero $\eta_j\to0$ such that
\begin{equation}\label{eq:younsi}
 \gamma(E)>0,\quad \gamma(h_{\eta_j}(E))=0,
 \qquad
 \gamma(J_{\eta/4})=1,\quad \alpha(J_{\eta/4})=1\ (\eta\ne0),\quad \alpha(\T)=0,
\end{equation}
where $h_\eta(\T)=J_{\eta/4}$ and $J_c$ is the Julia set of $z\mapsto z^2+c$. The sets of zero capacity in \eqref{eq:younsi} are special subsets of those Julia sets; we use these properties of the motion from \cite{Y25}.

Fix $0<\rho<1$, replace $h_\eta$ by $h_{\rho\lambda}$ and discard finitely many terms so that $\lambda_j=\eta_j/\rho\in\D$. Joint continuity on $\{|\eta|\le\rho\}\times\T$ supplies $R\ge2$ such that all circle images, and hence all images of $E$, lie in $\overline B(0,R)$. Choose $B_0>3R$ and, for $0<\delta\le1$, put $L=E\cup(B_0+\delta\T)$. On $L\cup\{\infty\}$ prescribe
\[
 g_\lambda(z)=h_{\rho\lambda}(z)\ (z\in E),\qquad
 g_\lambda(B_0+\delta\zeta)=B_0+\delta h_{\rho\lambda}(\zeta)\ (\zeta\in\T),
 \qquad g_\lambda(\infty)=\infty .
\]
The two finite image sets stay disjoint because their distance is at least $B_0-2R>0$, so this is a holomorphic motion, and S\l{}odkowski's theorem \cite{Slodkowski} extends it to $\widehat\CC$ fixing infinity. Set
\[
 H_\lambda(z_1,z')=(g_\lambda(z_1),z'),\qquad K=L\times Q .
\]
Joint continuity of $g$ follows from the planar $\lambda$-lemma, so $H$ is a holomorphic motion in the sense above.

By Proposition~\ref{prop:products}, $a:=\kappa_d(E\times Q)>0$. All sets $g_\lambda(L)$ lie in the fixed disk of radius $R_*=B_0+R+1$. Analytic capacity is semiadditive \cite[Theorem 1.1]{T03}; let $S$ be its constant. By \eqref{eq:younsi} and homogeneity,
\[
 \gamma(g_{\lambda_j}(L))
 \le S\bigl(\gamma(h_{\eta_j}(E))+\gamma(B_0+\delta J_{\eta_j/4})\bigr)=S\delta,
\]
so \eqref{eq:product} gives $\kappa_d(H_{\lambda_j}(K))\le B_{d,R_*}S\delta$, while monotonicity gives $\kappa_d(K)\ge a$. Choosing $\delta$ with $B_{d,R_*}S\delta<a/2$ proves \eqref{eq:lipjump}. Since $L$ has finite length, $\alpha(L)=0$ and hence $\kappa_d^c(K)=0$; for $\lambda\ne0$, monotonicity of $\alpha$ and \eqref{eq:younsi} give $\alpha(g_\lambda(L))\ge\alpha(B_0+\delta J_{\rho\lambda/4})=\delta$, so $\kappa_d^c(H_\lambda(K))\ge A_{d,R_*}\delta$, which is \eqref{eq:cjump}.

It remains to see that $\lambda\mapsto\Clog(H_\lambda(K))$ is positive and continuous. By the extended $\lambda$-lemma and the local H\"older estimates for quasiconformal maps \cite[Ch.~12]{AIM}, for $\lambda$ near any $\lambda_0$ there are uniform $c>0$ and $\beta\ge1$ with
\begin{equation}\label{eq:planarholder}
 |g_\lambda(z)-g_\lambda(w)|\ge c|g_{\lambda_0}(z)-g_{\lambda_0}(w)|^\beta
 \qquad(z,w\in L).
\end{equation}
Together with $|p-q|\ge D^{1-\beta}|p-q|^\beta$ for $p,q\in Q$, $D=\max\{1,\diam Q\}$, and with $(a^{2\beta}+b^{2\beta})^{1/2}\ge2^{(1-\beta)/2}(a^2+b^2)^{\beta/2}$, this gives \eqref{eq:holder} for the product maps $(z,p)\mapsto(g_\lambda(z),p)$, and Proposition~\ref{prop:criterion} applies. Positivity follows because each image $H_\lambda(K)=g_\lambda(L)\times Q$ contains a translate of $Q$, namely $\{w\}\times Q$ for any $w\in g_\lambda(L)$, and the normalized Lebesgue measure on $Q$ has finite logarithmic energy: with $k=d-2\ge1$ the near-diagonal integral is bounded by a multiple of $\int_0^1r^{k-1}\log(1/r)\,dr=1/k^2$. The subharmonicity of $\log\Clog$ is \cite[Theorem 4.1]{P23}; it holds for every holomorphic motion in $\CC^m$.
\end{proof}

The jump of the $C^1$ harmonic capacity in Theorem~\ref{thm:main} has a local removability interpretation.

\begin{corollary}\label{cor:removability}
Let $m\ge2$, and let $K$ and $H$ be as in Theorem~\ref{thm:main}. Then $K$ is removable for $C^1$ harmonic functions, and $H_\lambda(K)$ is nonremovable for each $0<|\lambda|<1$.
\end{corollary}
\begin{proof}
By the local characterization of Mattila and Paramonov \cite[Proposition 2.2]{MP}, a compact set is removable for this class precisely when its $C^1$ harmonic capacity vanishes. Apply the characterization at zero and at each nonzero parameter.
\end{proof}

Rebasing the B\"ottcher motion used in this construction also shows that Lipschitz harmonic null sets need not remain null.

\begin{proposition}[Removability for the Lipschitz capacity is not preserved]\label{prop:upward}
For every $m\ge2$ there exist a compact set $K\subset\CC^m$, a holomorphic motion $F:\D\times\CC^m\to\CC^m$ and a parameter $\lambda^*\ne0$ such that
\[
 \kappa_{2m}(K)=0,\qquad \kappa_{2m}(F_{\lambda^*}(K))>0 .
\]
Thus a motion can take a set of zero Lipschitz harmonic capacity to one of positive capacity. This statement concerns preservation of null sets; by itself it does not establish a discontinuity.
\end{proposition}

\begin{proof}[Proof of Proposition~\ref{prop:upward}]
Put $d=2m$. Let $h$ be the B\"ottcher holomorphic motion of $\widehat\CC$ and $E\subset\T$ the compact set from \eqref{eq:younsi}, so that $h$ fixes $\infty$, $\gamma(E)>0$, and $\gamma(h_{\eta_n}(E))=0$ for a sequence $\eta_n\to0$, $\eta_n\ne0$. Fix $n$ with $|\eta_n|<1/2$ and put $E'=h_{\eta_n}(E)$, so that $\gamma(E')=0$.

Rebase the motion at $\eta_n$: for $|\mu|<1-|\eta_n|$ define
\[
 g_\mu=h_{\eta_n+\mu}\circ h_{\eta_n}^{-1}.
\]
Then $g$ is a holomorphic motion of $\widehat\CC$ based at $0$ and fixing $\infty$: indeed $h$ is such a motion and $h_{\eta_n}^{-1}$ is a fixed homeomorphism, so $g_0=\mathrm{id}$, each $g_\mu$ is injective, and $\mu\mapsto g_\mu(x)=h_{\eta_n+\mu}(h_{\eta_n}^{-1}(x))$ is holomorphic for every fixed $x$. Moreover
\[
 g_{-\eta_n}(E')=h_0(E)=E,
\]
because $h_{\eta_n}^{-1}(E')=E$ and $h_0=\mathrm{id}$. Re-scaling the parameter turns $g$ into a holomorphic motion of $\D$, still denoted by $g$, with $g_0=\mathrm{id}$ and $g_{\lambda^*}(E')=E$ for some $\lambda^*\ne0$. Lift to $\CC^m$ by
\[
 F_\lambda(z_1,z')=(g_\lambda(z_1),z'),\qquad K=E'\times Q,\quad Q=[0,1]^{2m-2}.
\]
By Proposition~\ref{prop:products},
\[
 \kappa_{2m}(K)=\kappa_d(E'\times Q)\asymp\gamma(E')=0,
 \qquad
 \kappa_{2m}(F_{\lambda^*}(K))=\kappa_d(E\times Q)\asymp\gamma(E)>0,
\]
which proves the claim.
\end{proof}

\begin{proposition}[Riesz continuity at the circle]\label{prop:riesz}
Let $h$ be the B\"ottcher motion with $h_\lambda(\T)=J_{\lambda/4}$. For every $0<s<2$,
\[
\Rcap_s(J_{\lambda/4})\longrightarrow\Rcap_s(\T)\qquad(\lambda\to0).
\]
For $0<s<1$ the limiting capacity is positive; for $1\le s<2$ it is zero. Also $\Clog(J_{\lambda/4})=1$ for every $\lambda\in\D$.
\end{proposition}

\begin{proof}
Normalized arclength makes the circle $1$-Ahlfors regular, so Corollary~\ref{cor:regularmotion}, applied to the B\"ottcher motion, gives the convergence $\Rcap_s(J_{\lambda/4})\to\Rcap_s(\T)$ for every $0<s<2$, positivity of the limit for $s<1$, and vanishing for $s\ge1$. For $0<s<1$ the equilibrium measure is normalized arclength $\sigma$: rotation averaging sends every probability measure on $\T$ to $\sigma$, and convexity of the Riesz energy (positive definiteness of the kernel \cite{Landkof}) cannot increase it under this averaging. Finally, the normalized exterior B\"ottcher map has leading coefficient one, so the exterior-map formula \cite[Ch.~5]{Ransford} gives $\Clog(J_{\lambda/4})=1$.
\end{proof}

\begin{remark}\label{rem:constants}
In Theorem~\ref{thm:main} one may take $a=\kappa_d(E\times Q)$ and $b=A_{d,R_*}\delta$, where $\delta>0$ satisfies $B_{d,R_*}S\delta<a/2$. These constants are independent of the parameter. The two jump sizes are constrained by the same choice of $\delta$.
\end{remark}

A fixed holomorphic shear gives nonproduct examples with the same two jumps. The proof uses inclusions between products with a smaller and a larger cube.

\begin{proposition}[Nonproduct sets with both jumps]\label{prop:stability}
Fix $m\ge2$ and any nonconstant entire map $\psi:\CC\to\CC^{m-1}$. There are $\varepsilon>0$ and a choice of $\delta$ in Theorem~\ref{thm:main} such that, for
\[
\Psi(w,z')=(w,z'+\varepsilon\psi(w)),\quad
\widetilde K=\Psi(K),\quad \widetilde H_\lambda=\Psi\circ H_\lambda\circ\Psi^{-1},
\]
the conclusions of that theorem hold with possibly different positive constants $a,b$. Every image $\widetilde H_\lambda(\widetilde K)$, including the base set, is nonproduct relative to $\CC\times\CC^{m-1}$.
\end{proposition}
\begin{proof}
The radius $R_*$ in the construction is independent of $0<\delta\le1$. Choose $\varepsilon>0$ such that $\sup_{|w|\le R_*}|\varepsilon\psi(w)|\le r_0<1/2$. Set $k=2m-2$ and
\[
Q_-=[r_0,1-r_0]^k,\qquad Q_+=[-r_0,1+r_0]^k.
\]
Coordinatewise comparison gives, for every parameter,
\[
g_\lambda(L)\times Q_-\subset\Psi(g_\lambda(L)\times Q)
\subset g_\lambda(L)\times Q_+.
\]
Scaling and translation in Proposition~\ref{prop:products} give constants $A_-,B_+>0$ for these two cubes, independent of $\delta$ and $\lambda$. Consequently
\[
\kappa_{2m}(\widetilde K)\ge A_-\gamma(E)=:a>0,\qquad
\kappa_{2m}(\widetilde H_{\lambda_j}(\widetilde K))\le B_+S\delta.
\]
Choose $\delta$ small enough that the last bound is less than $a/2$. Similarly, $\alpha(L)=0$ gives $\kappa_{2m}^c(\widetilde K)=0$, whereas $\alpha(g_\lambda(L))\ge\delta$ gives
\[
\kappa_{2m}^c(\widetilde H_\lambda(\widetilde K))\ge A_-\delta>0\quad(\lambda\ne0).
\]
The global biholomorphism $\Psi$ makes $\widetilde H$ a holomorphic motion based at the identity. On the bounded sets in question, $\Psi$ and its inverse have uniform Lipschitz bounds, since $\psi'$ is bounded on the relevant disk. Thus the lower H\"older estimates for $H$ survive conjugation, and Proposition~\ref{prop:criterion} gives logarithmic continuity. Each image contains a translate of $Q_-$, so its logarithmic capacity is positive.

Finally, the slices of the image are $Q+\varepsilon\psi(w)$, $w\in g_\lambda(L)$. If all these slices agreed, boundedness of $Q$ would force $\psi$ to be constant on $g_\lambda(L)$. This infinite compact set has an accumulation point, so the identity theorem would make every component of $\psi$ constant on $\CC$, a contradiction.
\end{proof}

\section{Harmonicity and equilibrium measures}\label{sec:harmonic}

The energy criteria in the preceding section control capacity by transporting suitable measures. We now study the equilibrium measures themselves. We begin with the case in which a single measure remains minimizing throughout the motion and log-capacity is harmonic. We then impose regularity on the moving sets and estimate how the minimizer changes, allowing its support to vary.

\subsection{Harmonicity on the equilibrium support}

\begin{proof}[Proof of Theorem~\ref{thm:equality}]
For a nonatomic probability measure $\nu$ on $K$ put
\[
 u_{x,y}(\lambda)=\log|F_\lambda(x)-F_\lambda(y)|,\qquad
 J_\nu(\lambda)=\iint u_{x,y}(\lambda)\,d\nu(x)d\nu(y),
\]
the diagonal being $\nu\times\nu$-null. Thus $-J_\nu(\lambda)$ is the energy of $(F_\lambda)_*\nu$. Each $u_{x,y}$ is subharmonic, and on a compact parameter disk the $u_{x,y}$ have a common finite upper bound $M$ by joint continuity and compactness of $K$, so reverse Fatou makes $J_\nu$ upper semicontinuous, and integrating the sub-mean inequality with Tonelli on the nonnegative functions $M-u_{x,y}$ shows that $J_\nu$ is subharmonic or identically $-\infty$ \cite[Ch.~2]{Ransford}.

Suppose $U(\lambda)=\log\Clog(K_\lambda)$ is finite and harmonic, and let $\nu$ be an equilibrium measure on $K$. The variational definition gives $J_\nu\le U$ with $J_\nu(0)=U(0)$, so the strong maximum principle for the subharmonic function $J_\nu-U$ gives $J_\nu=U$ throughout $\D$. In particular all energies are finite and the transported measure is minimizing at every parameter, which is (i).

Fix a closed disk $\overline B(\lambda_0,r)\subset\D$ and define, off the diagonal,
\[
 D(x,y)=\frac1{2\pi}\int_0^{2\pi}u_{x,y}(\lambda_0+re^{i\theta})\,d\theta-u_{x,y}(\lambda_0).
\]
The function $D$ is nonnegative and continuous off the diagonal. To integrate it, use a common upper bound $M$ on the closed parameter disk and apply Tonelli to $M-u_{x,y}$ on its boundary. Its iterated integral equals the circular average of $M-U$, which is finite. The center integral is finite as well. Fubini and harmonicity of $U$ now give $\iint D\,d\nu\,d\nu=0$. If $D$ were positive at a distinct pair in $\supp\nu$, continuity would make it positive on a product of two disjoint neighbourhoods of positive $\nu$-measure, a contradiction. Hence the mean equality holds for every such pair on every parameter disk, which is (ii).

Conversely, assume (i) and (ii). On a relatively compact connected parameter domain containing $0$, choose a common upper bound $M$ for the $u_{x,y}$. The functions $M-u_{x,y}$ are nonnegative and harmonic for distinct support pairs, so Harnack's inequality along a finite chain of disks bounds their values on a smaller compact set by a fixed multiple of $M-u_{x,y}(0)$, which is integrable because the base energy is finite. Dominated convergence and Fubini give continuity and the mean equality for $J_\nu$, which is therefore finite and harmonic on $\D$ and equals $U$ by (i).

Finally, let $v(\lambda)=F_\lambda(x)-F_\lambda(y)$ for a fixed distinct support pair. The computation
\[
 \Delta_\lambda\log|v|
 =2\,\frac{S\sum_\ell|v'_\ell|^2-\bigl|\sum_\ell v'_\ell\overline{v_\ell}\bigr|^2}{S^2}\ge0,
 \qquad S=\sum_{\ell=1}^m|v_\ell|^2,
\]
shows, by equality in Cauchy--Schwarz, that $\log|v|$ is harmonic precisely when $v'(\lambda)$ is a complex multiple of $v(\lambda)$ at every parameter. Since $v$ never vanishes, its projective direction is then locally constant, hence constant on $\D$, and a nowhere-zero holomorphic scalar $a_{x,y}$ with $v=a_{x,y}v(0)$ exists because injectivity gives $v(0)=x-y\ne0$. The converse is immediate.
\end{proof}

If the equilibrium support is not contained in a complex affine line, the chordwise identities \eqref{eq:direction} have a common scalar factor.

\begin{corollary}[Rigidity]\label{cor:rigidity}
Under the hypotheses of Theorem~\ref{thm:equality}, suppose $\log\Clog(K_\lambda)$ is harmonic. Let $S$ be the support of any equilibrium measure of $K$. If $S$ is not contained in a complex affine line, there are holomorphic $a:\D\to\CC\setminus\{0\}$ and $b:\D\to\CC^m$, with $a(0)=1$ and $b(0)=0$, such that
\begin{equation}\label{eq:similarity}
F_\lambda(x)=a(\lambda)x+b(\lambda)\qquad(x\in S,\ \lambda\in\D),
\end{equation}
and then $\Clog(K_\lambda)=|a(\lambda)|\Clog(K)$. If $S=K$, the converse holds as well.
\end{corollary}

\begin{proof}[Proof of Corollary~\ref{cor:rigidity}]
Choose $x_0,x_1,x_2\in S$ with $v_1=x_1-x_0$ and $v_2=x_2-x_0$ complex-linearly independent. By \eqref{eq:direction},
\[
 F_\lambda(x_i)-F_\lambda(x_0)=a_i(\lambda)v_i,\qquad
 a_2v_2-a_1v_1=a_{12}(v_2-v_1),
\]
so independence gives $a_1=a_2=a_{12}=:a$. For $x\in S\setminus\{x_0\}$ the vector $x-x_0$ is independent of at least one of $v_1,v_2$, and the same argument shows that its chord scalar is also $a$. Setting $b=F_\lambda(x_0)-ax_0$ proves \eqref{eq:similarity}. Since the transported measure is equilibrium, its logarithmic energy equals the base energy minus $\log|a|$, which gives the capacity formula. If $S=K$, a motion of the displayed form maps the whole set by a similarity, and \eqref{eq:scaling} proves the converse.
\end{proof}

\subsection{Energy operators on regular curves}

The harmonicity criterion describes a rigid situation: an equilibrium measure remains minimizing after transport. For a general deformation the minimizer changes, and continuity of the minimum energy alone gives no quantitative estimate for that change. On a $C^{2,\alpha}$ embedded curve one can keep the logarithmic singularity fixed and treat the geometry as a compact perturbation. Coercivity then controls the difference of the minimizers, including at parameters where their supports change. In this subsection the parameter is real and the deformation is $C^2$; holomorphic dependence is not needed for the stability estimate.

Write $m=d\theta/(2\pi)$ on $\T$. For a real distribution $v$ of mean zero, set
\[
\|v\|_{-1/2}^2=\sum_{n\ne0}\frac{|\widehat v(n)|^2}{2|n|},
\qquad \widehat v(n)=\langle v,e^{-in\theta}\rangle.
\]
The distributions for which this sum is finite form the real Hilbert space $H^{-1/2}_0(\T)$. Measures are identified with distributions using integration, and densities are taken relative to $m$. Let $L$ denote convolution with $-\log|1-e^{i\theta}|$; its nonzero Fourier multipliers are $1/(2|n|)$ and its constant multiplier is zero.

We recall the strict positivity needed for the variational argument. If $\eta$ is a compactly supported real signed measure of total mass zero and its logarithmic kernel is absolutely integrable against $|\eta|\otimes|\eta|$, then
\begin{equation}\label{eq:gaussianlog}
I_{\log}(\eta)=\frac12\int_0^\infty
\iint e^{-u|X-Y|^2}\,d\eta(X)d\eta(Y)\,\frac{du}{u}\ge0,
\end{equation}
with equality only for $\eta=0$. Indeed,
$-\log r=\frac12\int_0^\infty(e^{-ur^2}-e^{-u})\,du/u$.
Truncating the integral gives kernels bounded in absolute value by $|\log r|$, so dominated convergence applies. The constant term vanishes because $\eta$ has mass zero. Each Gaussian quadratic form is nonnegative by its positive Fourier transform, and is strictly positive for nonzero $\eta$: its Fourier representation integrates $|\widehat\eta|^2$ against an everywhere positive Gaussian.

\begin{lemma}[Coercivity of the curve energy]\label{lem:curvecoercivity}
Fix $0<\alpha<1$. Let $X:\T\to\R^d$ be a $C^{2,\alpha}$ embedding with nowhere vanishing tangent. Then
\[
-\log|X(z)-X(w)|=-\log|z-w|-H_X(z,w),
\]
where $H_X$ is real, symmetric and belongs to $C^{1,\alpha}(\T^2)$. On real smooth densities of mean zero, the pulled-back logarithmic energy extends to a bounded quadratic form $\mathcal E_X$ on $H^{-1/2}_0(\T)$, and
\begin{equation}\label{eq:curvecoercivity}
c_X\|v\|_{-1/2}^2\le\mathcal E_X(v,v)
\le C_X\|v\|_{-1/2}^2
\qquad(v\in H^{-1/2}_0(\T))
\end{equation}
for some $0<c_X\le C_X<\infty$. The constants can be chosen uniformly on a compact set of such embeddings in $C^{2,\alpha}$.
\end{lemma}
\begin{proof}
Off the diagonal set $H_X(z,w)=\log(|X(z)-X(w)|/|z-w|)$. In angular coordinates the squared ratio extends in $C^{1,\alpha}$ across the diagonal, with value $|\partial_\theta X(e^{i\theta})|^2$. This follows by writing each difference as the angular difference times the integral of its derivative. The extended ratio is strictly positive by regularity on the diagonal and injectivity off it. Hence $H_X\in C^{1,\alpha}(\T^2)$. The same representation shows that $X\mapsto H_X$ is twice continuously differentiable, locally from the open set of regular $C^{2,\alpha}$ embeddings into $C^{1,\alpha}(\T^2)$: divided differences depend linearly on $X$, and the squared norm and logarithm are smooth operations where the ratio is bounded away from zero.

Let $T_X$ be its integral operator and let $\Pi$ subtract the mean. The form is
\[
\mathcal E_X(v,v)=\|v\|_{-1/2}^2-\langle T_Xv,v\rangle.
\]
Fix $0<\beta<\alpha$. The H\"older difference estimate for the first derivatives of $H_X$ implies $H_X\in H^{1+\beta}(\T^2)$. Indeed, their fractional Sobolev seminorms are bounded near the origin by a constant times $\int_0^1 r^{2\alpha-2\beta-1}\,dr$. If $h_{pq}$ are the double Fourier coefficients, then
\[
\sum_{p,q\in\mathbb Z}(1+p^2+q^2)^{1+\beta}|h_{pq}|^2<\infty.
\]
For $-1/2\le s\le0$ put $r=1+\beta+s$. The inequality
\[
(1+p^2)^r(1+q^2)^{-s}\le(1+p^2+q^2)^{1+\beta}
\]
and Cauchy--Schwarz on the Fourier matrix give
\begin{equation}\label{eq:kernelgain}
T_X:H^s(\T)\longrightarrow H^{1+\beta+s}(\T)
\quad\text{boundedly}\qquad(-1/2\le s\le0).
\end{equation}
In particular $T_X:H^{-1/2}\to H^{1/2}$ is compact. Symmetry therefore represents its quadratic form by a compact self-adjoint operator on $H^{-1/2}_0$. For smooth real $v$, the Gaussian identity \eqref{eq:gaussianlog}, applied to $X_*(vm)$, makes $\mathcal E_X(v,v)$ nonnegative, and strictly positive unless $v=0$. Density gives nonnegativity on the Hilbert space.

If $\mathcal E_X(v,v)=0$, nonnegativity and polarization imply $\mathcal E_X(v,w)=0$ for every $w$. Thus $\Pi(L-T_X)v=0$ in distributions, and
\[
v=2|D|\Pi T_Xv,
\]
where $|D|$ has Fourier multiplier $|n|$. Equation~\eqref{eq:kernelgain} improves the Sobolev exponent of $v$ by $\beta$ whenever that exponent lies in $[-1/2,0]$. Iterating finitely many times gives $v\in L^2(\T)$. The logarithmic kernel is absolutely integrable against $|v|m\otimes|v|m$: for the circular part this follows from Young's inequality and the integrability of $|\log|1-e^{i\theta}||$, and the remaining kernel is bounded. Thus \eqref{eq:gaussianlog} applies to $X_*(vm)$ and gives $v=0$. The form is the identity minus a compact self-adjoint operator, so the spectral theorem gives a strictly positive lower bound. The upper bound follows from boundedness. On a compact set of $C^{2,\alpha}$ embeddings the kernels vary continuously in $C^{1,\alpha}$, hence the operators vary continuously in norm; local persistence of the positive lower bound and a finite covering give uniform constants.
\end{proof}

We next identify the extended form on differences of finite-energy probabilities. In angular coordinates write $K_\rho(\theta)=-\log|1-\rho e^{i\theta}|$ for $0<\rho<1$ and $K=K_1$. Write $I_\rho(\mu,\nu)$ for the integral of $K_\rho(\theta-\phi)$ against $\mu\otimes\nu$. Since $|1-\rho e^{i\theta}|^2=(1-\rho)^2+\rho|1-e^{i\theta}|^2$, we have
\[
-\log 2\le K_\rho\le K-\tfrac12\log\rho .
\]
For a probability $\mu$ of finite circular energy, these bounds give dominated convergence for $I_\rho(\mu,\mu)$ as $\rho\uparrow1$. Expanding $K_\rho$ in its absolutely convergent Fourier series and using monotone convergence on the resulting sum yields
\[
I_{\T}(\mu)=\lim_{\rho\uparrow1}\sum_{n\ge1}\frac{\rho^n}{n}|\widehat\mu(n)|^2
=\|\mu-m\|_{-1/2}^2 .
\]

For two such probabilities $\mu,\nu$, Cauchy--Schwarz applied to the regularized Fourier series gives
\[
|I_\rho(\mu,\nu)|\le I_{\T}(\mu)^{1/2}I_{\T}(\nu)^{1/2}.
\]
Fatou's lemma applied to $K_\rho+\log 2$ now gives $K+\log 2\in L^1(\mu\otimes\nu)$. For $\rho\ge1/2$ the same kernel bounds give an integrable majorant independent of $\rho$, so $I_\rho(\mu,\nu)\to I_{\T}(\mu,\nu)$. Polarization therefore gives $I_{\T}(\mu-\nu)=\|\mu-\nu\|_{-1/2}^2$. Since the curve kernel differs from $K$ by the bounded continuous kernel $-H_X$, circular and curve energies are finite for the same probabilities, and $\mathcal E_X(\mu-\nu,\mu-\nu)$ is the logarithmic energy of $X_*(\mu-\nu)$.

\begin{theorem}[Stability under regular deformations]\label{thm:smoothstability}
Let $0<\alpha<1$, let $J\subset\R$ be an open interval, and let $X\in C^2(J;C^{2,\alpha}(\T;\R^d))$, with $X_t$ an embedding with nowhere vanishing tangent for every $t\in J$. Let $\mu_t$ be the pullback to $\T$ of the logarithmic equilibrium measure on $X_t(\T)$. For every compact interval $J_0\subset J$ there is $C_{J_0}<\infty$ such that
\begin{equation}\label{eq:sobolevstability}
\|\mu_t-\mu_s\|_{-1/2}\le C_{J_0}|t-s|
\qquad(s,t\in J_0).
\end{equation}
Moreover $U(t)=\log\Clog(X_t(\T))$ belongs to $C^{1,1}_{\mathrm{loc}}(J)$, and
\begin{equation}\label{eq:curvevariation}
U'(t)=\iint_{\T^2}\partial_t H_t(z,w)\,d\mu_t(z)d\mu_t(w),
\qquad H_t=H_{X_t}.
\end{equation}
Neither full support nor an a priori bound on the equilibrium densities is assumed.
\end{theorem}
\begin{proof}
The boundary probability $m$ has finite energy, so a minimizing probability exists by compactness and lower semicontinuity. The preceding energy identity and \eqref{eq:curvecoercivity} give strict convexity on finite-energy probabilities, hence uniqueness. On a compact parameter interval, comparison with $m$ gives
\[
I_{\T}(\mu_t)=V_{\log}(X_t(\T))+\iint H_t\,d\mu_t^2
\le2\sup_{t\in J_0}\|H_t\|_\infty.
\]
In particular all differences below lie in $H^{-1/2}_0$.

Write $\mathcal E_t$ also for the bilinear energy of finite-energy measures. Minimality along the segment joining $\mu_s$ and $\mu_t$ gives, with $v=\mu_t-\mu_s$,
\[
\mathcal E_s(\mu_s,v)\ge0,\qquad
\mathcal E_t(\mu_t,v)\le0.
\]
Subtracting these inequalities and using $\mathcal E_s-\mathcal E_t=T_t-T_s$ yields
\[
c\|v\|_{-1/2}^2\le\mathcal E_s(v,v)
\le\langle(T_t-T_s)\mu_t,v\rangle.
\]
Because $\mu_t$ is a probability and $t\mapsto H_t$ is $C^2$ with values in $C^{1,\alpha}$, the mean-zero part of $(T_t-T_s)\mu_t$ has $H^{1/2}$ norm at most $C|t-s|$, uniformly on $J_0$. This follows, for example, from a uniform $C^1$ bound in its first variable. Duality proves \eqref{eq:sobolevstability}.

Put $\Phi_t(\mu)=\iint H_t\,d\mu^2-I_{\T}(\mu)$, so $U(t)=\Phi_t(\mu_t)$. Testing each maximizer in the other problem gives
\[
\iint(H_t-H_s)\,d\mu_s^2\le U(t)-U(s)
\le\iint(H_t-H_s)\,d\mu_t^2.
\]
The norm convergence in \eqref{eq:sobolevstability} implies weak convergence of the probabilities: first test against smooth functions, then use uniform approximation for continuous functions. Divide the displayed inequalities by $t-s$ and let $t\to s$. Uniform differentiability of $H_t$ proves \eqref{eq:curvevariation}. Finally, subtract the derivative formulas at two parameters. The change of $\partial_t H_t$ contributes $O(|t-s|)$ in supremum norm. The change of the product measure is
$(\mu_t-\mu_s)\otimes\mu_t+\mu_s\otimes(\mu_t-\mu_s)$;
integrating one variable of the $C^{1,\alpha}$ kernel gives a uniformly bounded $H^{1/2}$ test function. Equation \eqref{eq:sobolevstability} therefore bounds this contribution by $O(|t-s|)$ as well. This proves local Lipschitz continuity of $U'$.
\end{proof}

The argument also works for several real parameters. On a compact convex parameter neighborhood, integrate the kernel derivatives along line segments to obtain \eqref{eq:sobolevstability} with the Euclidean parameter distance; testing coordinate increments gives \eqref{eq:curvevariation} for each partial derivative. The same duality estimate makes the gradient locally Lipschitz. In particular, this applies to a holomorphic motion whenever its parametrized images form a $C^2$ family with values in regular $C^{2,\alpha}$ embeddings. This is a spatial regularity assumption on the motion, not a consequence of holomorphic dependence of each point. The proof uses a positive gain $\beta$ in \eqref{eq:kernelgain}; it does not establish the same result for arbitrary $C^{1,\alpha}$ curves.

\begin{corollary}[Finitely many components]\label{cor:multicurve}
The conclusions of Theorem~\ref{thm:smoothstability} hold for a finite disjoint union of regular closed curves. More precisely, let $0<\alpha<1$, let $J\subset\R$ be an open interval, and let $X_j\in C^2(J;C^{2,\alpha}(\T;\R^d))$, $1\le j\le k$, with $X_{j,t}$ regular embeddings whose images are pairwise disjoint at every $t$. Pull back the equilibrium measure to the disjoint union of $k$ copies of $\T$. For distributions write $v_j(\T)=\langle v_j,1\rangle$. On $v=(v_1,\ldots,v_k)$ of total mass zero, use the norm
\[
\|v\|_{\mathcal X}^2=\sum_{j=1}^k
\left(|v_j(\T)|^2+\sum_{n\ne0}\frac{|\widehat v_j(n)|^2}{2|n|}\right).
\]
Then $\|\mu_t-\mu_s\|_{\mathcal X}\le C_{J_0}|t-s|$ on compact parameter intervals, and the logarithm of capacity is locally $C^{1,1}$.
\end{corollary}
\begin{proof}
For equal component indices retain the kernels $H_{j,t}$ of Lemma~\ref{lem:curvecoercivity}; for $i\ne j$ set
\[
H_{ij,t}(z,w)=\log|X_{i,t}(z)-X_{j,t}(w)|.
\]
Disjointness and compactness give uniform separation on compact parameter intervals. The cross kernels are therefore $C^{2,\alpha}$ in the spatial variables and $C^2$ in the parameter with values at least in $C^{1,\alpha}$. The full energy equals the sum of the circular energies minus the quadratic form of this kernel matrix. Relative to $\|\cdot\|_{\mathcal X}^2$, it differs from the identity by a compact self-adjoint operator: the kernel terms are compact by \eqref{eq:kernelgain}, and the component mass terms have finite rank.

Nonnegativity on the subspace of total mass zero follows by smooth approximation and \eqref{eq:gaussianlog}. If the energy of $v$ is zero, testing separately against zero-mean distributions on each component gives
\[
v_j-v_j(\T)m=2|D|\Pi(Tv)_j.
\]
The same Sobolev gain as in \eqref{eq:kernelgain}, iterated finitely many times, gives $v_j\in L^2$ for all $j$. Cross energies are absolutely integrable by separation, and self-energies by Young's inequality. Strict positivity in \eqref{eq:gaussianlog} forces $v=0$; disjointness of the images ensures that a nonzero vector of measures cannot have zero total pushforward. The spectral argument gives uniform coercivity on compact parameter intervals.

As a competitor take $m/k$ on each copy of $\T$. Its circular self-energies vanish, and the regular kernels are uniformly bounded. The resulting uniform circular-energy bound places all differences of equilibrium measures in $\mathcal X$. The two first-variation inequalities from Theorem~\ref{thm:smoothstability} give
\[
c\|\mu_t-\mu_s\|_{\mathcal X}^2
\le\langle(T_t-T_s)\mu_t,\mu_t-\mu_s\rangle
\le C|t-s|\|\mu_t-\mu_s\|_{\mathcal X}.
\]
Here the component constants are controlled in the dual norm as well as the nonzero Fourier modes. The envelope argument and the same dual estimate for $\partial_t H_{ij,t}$ give a locally Lipschitz derivative of log-capacity.
\end{proof}

Support need not vary continuously even in an analytic family of these curves. The following example also shows why the regularity conclusion cannot in general be improved to $C^2$. Rotational reduction of logarithmic equilibrium problems has a substantial history; for sets of revolution in $\R^3$, Hardin, Saff and Stahl \cite{HSS} use it to study the part of the set carrying equilibrium mass. Here orthogonality of three complex coordinate axes makes all cross-interactions constant and permits an exact calculation of the parameter transition.

\begin{theorem}[An explicit support transition]\label{thm:supporttransition}
In $\CC^3$ let
\[
\begin{gathered}
C_1=\{(z,0,0):|z|=1\},\qquad
C_2=\{(0,z,0):|z|=1\},\\
C_3(r)=\{(0,0,z):|z|=r\},\qquad r>0,
\end{gathered}
\]
and put $K_r=C_1\cup C_2\cup C_3(r)$. Let $\sigma_1,\sigma_2,\sigma_{3,r}$ be the normalized arclength probabilities on these circles. Define
\[
a=\tfrac14\log2,\qquad c(r)=\tfrac12\log(1+r^2),\qquad
d(r)=2c(r)-a-\log r,\qquad r_* =\sqrt{\sqrt2-1}.
\]
Then $d(r)>0$, and the equilibrium measure and capacity are
\begin{align}
\mu_r&=\frac{1-p(r)}2(\sigma_1+\sigma_2)+p(r)\sigma_{3,r},
&p(r)&=\frac{(c(r)-a)_+}{d(r)},\label{eq:transitionmeasure}\\
\log\Clog(K_r)&=a+\frac{(c(r)-a)_+^2}{d(r)}.\label{eq:transitioncapacity}
\end{align}
Here $x_+=\max\{x,0\}$. Thus $\supp\mu_r=C_1\cup C_2$ for $r\le r_*$, while $\supp\mu_r=K_r$ for $r>r_*$.

The ambient maps
\[
F_\lambda(z_1,z_2,z_3)=(z_1,z_2,(1+\lambda)z_3),\qquad \lambda\in\D,
\]
give a holomorphic motion of $K_{r_*}$. Its log-capacity is locally $C^{1,1}$, but is not $C^2$ at $\lambda=0$. Along the real parameter $t$, the pulled-back equilibrium measure is locally Lipschitz in total variation but is not weakly differentiable at zero. The supports of the equilibrium measures on the moving sets are discontinuous at zero in the Hausdorff metric.
\end{theorem}
\begin{proof}
Distances between different coordinate circles are constant: they are $\sqrt2$ between $C_1$ and $C_2$, and $\sqrt{1+r^2}$ between either of these and $C_3(r)$. For fixed masses on the circles, each self-energy is uniquely minimized by the corresponding normalized arclength measure. This follows from the circular Fourier energy identity and scaling; all cross-energies depend only on the masses. Infinite self-energy cannot minimize, since finite-energy competitors exist.

Write the mass on $C_3(r)$ as $p\in[0,1]$. The remaining masses $q_1,q_2$ satisfy $q_1+q_2=1-p$, and their contribution to negative energy is $q_1q_2\log2$. It is maximized uniquely at $q_1=q_2=(1-p)/2$. Thus log-capacity is the maximum over $0\le p\le1$ of
\[
\Phi_r(p)=a(1-p)^2+2c(r)p(1-p)+p^2\log r
=a+2(c(r)-a)p-d(r)p^2.
\]
Since
\[
d(r)=\log(r+r^{-1})-a\ge\tfrac34\log2>0,
\qquad d(r)-(c(r)-a)=\tfrac12\log(1+r^{-2})>0,
\]
the maximizing mass is zero if $c(r)\le a$, and is $(c(r)-a)/d(r)\in(0,1)$ otherwise. The equality $c(r)=a$ is equivalent to $r=r_*$. This proves \eqref{eq:transitionmeasure}--\eqref{eq:transitioncapacity} and the support assertions, including the critical value, where the maximizing mass is still uniquely zero.

For $\lambda\in\D$, the scalar $1+\lambda$ is nonzero, so $F_\lambda$ is an invertible complex-linear map, $F_0$ is the identity, and its image set is $K_{r_*|1+\lambda|}$. Thus the transition locus is the smooth arc $|1+\lambda|=1$ in $\D$. The functions $c$ and $d$ are analytic for $r>0$, and the positive part squared is $C^{1,1}$, which gives the stated local regularity on the parameter disk.

To determine the regularity at zero, put
\[
\kappa=1-\frac1{\sqrt2}>0,\qquad d_*=d(r_*)=a-\log r_*>0.
\]
For real $-1<t<1$, $r=r_*(1+t)$ and
\[
c(r_*(1+t))-a=\kappa t+O(t^2).
\]
It follows that, as $t\to0$,
\begin{align}
p(r_*(1+t))&=\frac{\kappa}{d_*}t_++O(t_+^2),\label{eq:transitionmassasymp}\\
U(t):=\log\Clog(F_t(K_{r_*}))
&=a+\frac{\kappa^2}{d_*}t_+^2+O(t_+^3).\label{eq:transitionasymp}
\end{align}
Each positive-side expression is analytic up to zero, while $U(t)=a$ for $t\le0$. Consequently the one-sided limits of $U''$ are $0$ and $2\kappa^2/d_*>0$, so $U$ is not twice differentiable at zero. The capacity itself is also $C^{1,1}$ and not twice differentiable there, by exponentiation.

Let $\nu_0=(\sigma_1+\sigma_2)/2$ and pull back all measures by $F_t$. Formula~\eqref{eq:transitionmeasure} becomes
\[
\widetilde\mu_t=\nu_0+p(r_*(1+t))(\sigma_{3,r_*}-\nu_0).
\]
With the convention $\|\eta\|_{\mathrm{TV}}=|\eta|(K_{r_*})$, disjoint supports give
\[
\|\widetilde\mu_t-\widetilde\mu_s\|_{\mathrm{TV}}
=2|p(r_*(1+t))-p(r_*(1+s))|.
\]
This proves local Lipschitz continuity. The continuous function on $K_{r_*}$ which is one on its third component and zero on the first two has integral $p(r_*(1+t))$; by \eqref{eq:transitionmassasymp} this integral is not differentiable at zero. This also proves failure of differentiability in $\mathcal X$. Finally, for $t>0$,
\[
d_H(\supp\mu_{r_*(1+t)},\supp\mu_{r_*})
=\sqrt{1+r_*^2(1+t)^2}\longrightarrow 2^{1/4}>0,
\]
where $d_H$ is Hausdorff distance.
\end{proof}

The transition is caused by a component acquiring mass, not by a collision or loss of smoothness of the moving curves. It proves sharpness of Corollary~\ref{cor:multicurve} and of the general finite-component regularity statement. It does not prove sharpness within the subclass of connected curves or polynomial graphs. At the critical value the potential equals the equilibrium constant on the unused circle as well; equality of potential on a component does not force it to carry equilibrium mass.

\subsection{Polynomial graphs and equilibrium measures}

The three-circle example reduces the equilibrium problem to the distribution of mass among components. On a single curve, loss of full support instead requires the measure to leave part of that curve. Polynomial graphs give a family in which the constant-potential equation can be solved as a signed problem at every parameter. Positivity of that solution determines whether it is the equilibrium measure; a loss of positivity leads to the constrained energy problem studied below.

Let $P(z)=\sum_{k=0}^N a_kz^k$, and write
\[
G_{\lambda,P}=\{(z,\lambda P(z)):|z|\le1\},\qquad
\Gamma_{\lambda,P}=\{(z,\lambda P(z)):|z|=1\}.
\]
Set $\varepsilon=|\lambda|^2$, let $m=d\theta/(2\pi)$ on $\T$, and define the polynomial divided difference
\[
Q(z,w)=\frac{P(z)-P(w)}{z-w},\qquad
H_\varepsilon(z,w)=\tfrac12\log(1+\varepsilon|Q(z,w)|^2).
\]
The quotient extends across $z=w$. The pulled-back energy kernel on the circle is
$-\log|z-w|-H_\varepsilon(z,w)$.

\begin{proposition}[Boundary reduction and the uniform measure]\label{prop:polyboundary}
For every polynomial $P$ and every $\lambda\in\CC$, the sets $G_{\lambda,P}$ and $\Gamma_{\lambda,P}$ have the same logarithmic capacity. The pushforward of $m$ is an equilibrium measure for both sets if and only if
\begin{equation}\label{eq:uniformcriterion}
z\longmapsto\int_\T H_\varepsilon(z,w)\,dm(w)
\quad\text{is constant on }\T.
\end{equation}
In particular, for $P(z)=z^n$, $n\ge1$, it is an equilibrium measure for every $\lambda$, and
\begin{equation}\label{eq:monomialcapacity}
\log\Clog(G_{\lambda,z^n})=
\frac1{4\pi}\int_0^{2\pi}\log\left(1+|\lambda|^2
\left|\sum_{j=0}^{n-1}e^{ij\theta}\right|^2\right)\,d\theta.
\end{equation}
\end{proposition}
\begin{proof}
The logarithm of the graph chord length is
$J(z,w)=\log|z-w|+H_\varepsilon(z,w)$.
It is separately subharmonic on the disk and bounded above. Sweep each variable to the circle using harmonic measure, leaving boundary points fixed. For the first term, Poisson majorization follows from the disk Green function for an interior pole and the Poisson formula for a boundary pole. The second term is continuous and subharmonic. Tonelli applied to a common upper bound minus $J$ justifies the two integrations, including competitors of infinite energy. Sweeping therefore cannot increase energy, and the two capacities agree.

The potential of the pushed-forward $m$, pulled back to $\T$, is $-\int H_\varepsilon(z,w)\,dm(w)$, since the circular logarithmic potential of $m$ is zero. If it is constant, every finite-energy probability $\nu$ on the boundary graph satisfies
\[
I_{\log}(\nu)-I_{\log}(m_\lambda)=I_{\log}(\nu-m_\lambda)\ge0,
\]
where $m_\lambda$ denotes that pushforward. The cross integral is finite because the potential of $m_\lambda$ is bounded and continuous; absolute integrability follows since the kernel is bounded below. Conversely, perturb $m$ by $(1+t g)m$, where $g$ is any real smooth function of mean zero and $t$ has either sign and is sufficiently small. Vanishing of the first variation implies \eqref{eq:uniformcriterion}. For $P(z)=z^n$, $|Q(z,w)|$ on the circle depends only on the angular difference. Thus \eqref{eq:uniformcriterion} holds, and integrating the constant potential gives \eqref{eq:monomialcapacity}.
\end{proof}

The same boundary representation gives a global modulus in the radial parameter. Put $C_P(\varepsilon)=\Clog(G_{\sqrt\varepsilon,P})$ for $\varepsilon\ge0$ and $M_P=\max_{\T^2}|Q|^2$. Then
\begin{equation}\label{eq:graphmodulus}
|\log C_P(\varepsilon)-\log C_P(\eta)|
\le\tfrac12 M_P|\varepsilon-\eta|\qquad(\varepsilon,\eta\ge0).
\end{equation}
Indeed, $|\partial_\varepsilon H_\varepsilon|\le M_P/2$. Integrating this bound against any boundary probability and then comparing the two minimum energies proves \eqref{eq:graphmodulus}. No assumption on the equilibrium densities is needed for this estimate.

The uniform measure generally changes when the polynomial has mixed terms. For small $|\lambda|$, the change can be computed explicitly. Write $|D|$ for the circular Fourier multiplier $|D|e^{ik\theta}=|k|e^{ik\theta}$, including $|D|1=0$.

\begin{proposition}[Equilibrium density for small polynomial graphs]\label{prop:polydensity}
Fix a polynomial $P$. For all sufficiently small $\varepsilon=|\lambda|^2\ge0$, the graph equilibrium measure is the pushforward of $f_\varepsilon m$, where $f_\varepsilon$ is smooth and strictly positive. In every fixed $C^k(\T)$ norm it depends real-analytically on $\varepsilon$ near zero and satisfies
\begin{equation}\label{eq:graphdensity}
f_\varepsilon=1+\varepsilon|D|A+O(\varepsilon^2),\qquad
A(z)=\int_\T|Q(z,w)|^2\,dm(w).
\end{equation}
Furthermore,
\begin{equation}\label{eq:generalgraphexpansion}
\log\Clog(G_{\lambda,P})
=\frac{|\lambda|^2}{2}\sum_{k=1}^N k|a_k|^2+O(|\lambda|^4).
\end{equation}
For $P(z)=z^2+az$, $a\ne0$, the density is
\[
f_\varepsilon(e^{i\theta})=1+2\varepsilon\operatorname{Re}(\overline a e^{i\theta})+O(\varepsilon^2).
\]
Consequently the uniform measure is not equilibrium for any sufficiently small nonzero $\lambda$ in this example.
\end{proposition}
\begin{proof}
Let $L$ be convolution on $\T$ with $-\log|1-e^{i\theta}|$. Its Fourier multiplier is $1/(2|k|)$ for $k\ne0$, and zero for $k=0$. Let $\Pi$ subtract the mean and put
\[
(T_\varepsilon f)(z)=\int_\T H_\varepsilon(z,w)f(w)\,dm(w),
\qquad B_\varepsilon=2|D|\Pi T_\varepsilon.
\]
A density of mean one has constant graph potential precisely when
$\Pi(Lf-T_\varepsilon f)=0$, or equivalently
\begin{equation}\label{eq:graphneumann}
f=1+B_\varepsilon f.
\end{equation}
The kernel $H_\varepsilon$ is smooth on $\T^2$ and real-analytic in $\varepsilon$ near zero, with every fixed derivative $O(\varepsilon)$. Its Fourier coefficients in the first variable decay faster than any power, uniformly in the second variable. Multiplication by $|k|$ preserves summable decay with any fixed number of derivatives. Hence $B_\varepsilon:C^0\to C^k$ has norm $O_k(\varepsilon)$ for each $k\ge0$. In particular, for small $\varepsilon$ the Neumann series
\[
f_\varepsilon=(1-B_\varepsilon)^{-1}1
\]
converges in $C^0$. Equation \eqref{eq:graphneumann} then gives smoothness and real-analytic dependence in every fixed $C^k$ norm. All images of $B_\varepsilon$ have mean zero, so $f_\varepsilon$ has mean one. It is real and uniformly close to one, hence strictly positive. Its potential is constant, and \eqref{eq:gaussianlog} proves minimality among all boundary probabilities, not only among smooth densities. Boundary reduction proves minimality on the full graph. The same strict positivity also gives uniqueness of the boundary minimizer.

Since $H_\varepsilon=\varepsilon|Q|^2/2+O(\varepsilon^2)$ smoothly, the Neumann series gives \eqref{eq:graphdensity}. The circular energy of $f_\varepsilon m$ is $O(\varepsilon^2)$, since $L1=0$. Thus the minimum graph energy is
\[
-\frac\varepsilon2\iint_{\T^2}|Q(z,w)|^2\,dm(z)dm(w)+O(\varepsilon^2).
\]
The monomials in
$Q(z,w)=\sum_{k=1}^N a_k\sum_{j=0}^{k-1}z^{k-1-j}w^j$
are pairwise orthogonal on $\T^2$, proving \eqref{eq:generalgraphexpansion}. Finally, when $P(z)=z^2+az$,
$A(z)=2+|a|^2+2\operatorname{Re}(\overline a z)$ on $\T$; applying $|D|$ proves the last assertion, since its nonzero first-order term cannot be canceled by an $O(\varepsilon^2)$ remainder.
\end{proof}

The curve estimate also applies to the radial graph parameter $\varepsilon$, including zero. One can apply the proof of Theorem~\ref{thm:smoothstability} directly to the smooth kernels $H_\varepsilon$ on compact intervals in $[0,\infty)$; the coercivity constants are uniform by Lemma~\ref{lem:curvecoercivity}. In particular the graph equilibrium probabilities $\mu_\varepsilon$ satisfy \eqref{eq:sobolevstability} with $t=\varepsilon$, and
\begin{equation}\label{eq:graphderivative}
\frac{d}{d\varepsilon}\log C_P(\varepsilon)
=\frac12\iint\frac{|Q(z,w)|^2}{1+\varepsilon|Q(z,w)|^2}
\,d\mu_\varepsilon(z)d\mu_\varepsilon(w).
\end{equation}
The derivative at zero is one-sided, and is locally Lipschitz up to zero. Thus \eqref{eq:graphmodulus} improves to $C^{1,1}$ regularity, without assuming full support.

The smallness restriction in the constant-potential equation can be removed. What may fail at a larger parameter is positivity of its solution, not invertibility of the equation.

\begin{proposition}[A full-support criterion at every parameter]\label{prop:fullsupport}
For every polynomial $P$ and every $\varepsilon\ge0$, the operator
$1-B_\varepsilon$ from \eqref{eq:graphneumann} is invertible on real $C(\T)$. The solution
\[
f_\varepsilon=(1-B_\varepsilon)^{-1}1
\]
has mean one, is real-analytic on $\T$, and depends real-analytically on $\varepsilon$ locally in every $C^k$ norm. It is a signed density a priori. The equilibrium measure on the boundary graph has full support if and only if $f_\varepsilon\ge0$ on $\T$; in that case it is the pushforward of $f_\varepsilon m$.
\end{proposition}
\begin{proof}
The operator $B_\varepsilon$ is compact on $C(\T)$, since it maps bounded sets to bounded sets in $C^1$. If $g=B_\varepsilon g$, then $g$ has mean zero and is smooth. Its graph potential is constant, so its energy is zero. Strict positivity in \eqref{eq:gaussianlog} gives $g=0$. The Fredholm alternative proves invertibility. The kernel is real-analytic in the angular variables and locally in $\varepsilon$. Its Fourier coefficients in either angular variable decay exponentially, uniformly in the other variable on a compact parameter neighborhood. Applying $|D|$ preserves exponential decay in a slightly smaller strip. Hence $f_\varepsilon=1+B_\varepsilon f_\varepsilon$ is real-analytic on the circle. Analyticity of the inverse locally on $C(\T)$, followed by the smoothing equation, gives analytic parameter dependence in every $C^k$ norm.

If $f_\varepsilon\ge0$, it is a probability density with constant potential and is therefore equilibrium by \eqref{eq:gaussianlog}. A nonzero real-analytic function cannot vanish on an arc, so its measure has full support.

Conversely, let $\mu$ be an equilibrium probability with full support on the circle and write $V$ for its energy and $u=L\mu-T_\varepsilon\mu$ for its pulled-back potential. First variations against normalized restrictions of $\mu$ show that $u\ge V$ $\mu$-almost everywhere; since $\int u\,d\mu=V$, equality holds $\mu$-almost everywhere. The potential is lower semicontinuous, so full support implies $u\le V$ everywhere: a point with $u>V$ would have a neighborhood of positive $\mu$-measure on which this inequality persists. First variations against normalized restrictions of $m$ to arbitrary measurable sets of positive $m$-measure give $u\ge V$ $m$-almost everywhere. These competitors have bounded densities and finite energy, and the cross energies are finite because their potentials are bounded. Hence $u=V$ $m$-almost everywhere.

The kernel of $L$ is integrable and $T_\varepsilon\mu$ is smooth, so the last equality holds in distributions. Its nonzero Fourier coefficients give $\mu=m+B_\varepsilon\mu$, where $B_\varepsilon$ acts on measures by its smooth kernel. Thus $\mu$ has a smooth, indeed real-analytic, density satisfying \eqref{eq:graphneumann}. Invertibility identifies this density with $f_\varepsilon$, which must be nonnegative.
\end{proof}

This criterion is implicit: it does not assert that the signed solution is nonnegative for every polynomial and every parameter. Strict positivity, which holds at $\varepsilon=0$, persists on an open parameter set. On that set the equilibrium density and log-capacity depend real-analytically on $\varepsilon$. The unconditional conclusion at all parameters is the $H^{-1/2}$ stability and $C^{1,1}$ regularity above.

The signed solution also measures the energetic cost of a loss of positivity. The next result is conditional on a transverse contact with zero; it does not assert that such a contact occurs for a given polynomial.

\begin{theorem}[Contact order and the energy deficit]\label{thm:contactorder}
Fix a polynomial $P$ and $\varepsilon_*>0$. Write
$f_t=f_{\varepsilon_*+t}$ for the signed solution in Proposition~\ref{prop:fullsupport}, $\mu_t$ for the pulled-back equilibrium probability, and
$U(t)=\log C_P(\varepsilon_*+t)$. Suppose that $f_0\ge0$ has exactly one zero $e^{i\theta_0}$ and, for some integer $k\ge1$ and constants $A,B>0$,
\begin{equation}\label{eq:transversecontact}
f_0(e^{i(\theta_0+x)})=Ax^{2k}+O(|x|^{2k+1}),
\qquad \left.\partial_t f_t(e^{i\theta_0})\right|_{t=0}=-B.
\end{equation}
Let $\mathcal E_t$ denote the boundary graph energy, and put
$U_{\rm sg}(t)=-\mathcal E_t(f_tm,f_tm)$. This is real-analytic near zero. For sufficiently small $t\le0$, one has $\mu_t=f_tm$ and $U(t)=U_{\rm sg}(t)$. For sufficiently small $t>0$, the equilibrium support is a proper subset of the boundary and
\begin{equation}\label{eq:contactdeficit}
U_{\rm sg}(t)-U(t)\asymp t^{2+1/k},\qquad
\|\mu_t-f_tm\|_{-1/2}\asymp t^{1+1/(2k)}.
\end{equation}
The constants in $\asymp$ are positive and independent of $t$. Moreover $\mu_t$ is differentiable at zero in $H^{-1/2}$ with derivative $f'_0m$, and $U''(0)=U_{\rm sg}''(0)$ exists. The function $U$ is not $C^3$ on any neighborhood of zero.
\end{theorem}
\begin{proof}
Rotate the angular coordinate so that $\theta_0=0$. Analytic dependence in $C^{2k+1}$ gives, uniformly for small $x,t$,
\begin{equation}\label{eq:contactexpansion}
f_t(e^{ix})=Ax^{2k}-Bt+
O(|x|^{2k+1}+|t||x|+t^2).
\end{equation}
Away from zero $f_0$ has a positive lower bound. Shrinking the coordinate neighborhood first and then the parameter interval shows that $f_t>0$ for $t<0$. For $t>0$, put $a=t^{1/(2k)}$. There are fixed positive constants $b,c,C$ such that
\[
f_t(e^{ix})\le-bt\quad(|x|\le ca),\qquad
\operatorname{supp} f_t^-\subset\{|x|\le Ca\},\qquad
0\le f_t^-\le Ct,
\]
where $f^-:=\max\{-f,0\}$. Proposition~\ref{prop:fullsupport} proves the assertions about full and proper support. Notice that these estimates concern the negative part of the signed density; they do not identify the endpoints of the actual equilibrium support.

The signed measure $f_tm$ of total mass one has constant potential. Thus for any finite-energy probability $\nu$, the cross term with the mass-zero measure $\nu-f_tm$ vanishes, giving
\begin{equation}\label{eq:projectiondeficit}
\Delta(t):=U_{\rm sg}(t)-U(t)
=\min_{\nu\in\PP(\T),\ I_{\log}(\nu)<\infty}
\mathcal E_t(\nu-f_tm,\nu-f_tm).
\end{equation}
Here finiteness of circular and graph logarithmic energies is equivalent because their difference is smooth. The minimum is attained at $\mu_t$. Lemma~\ref{lem:curvecoercivity} supplies uniform coercivity near zero.

Choose a nonzero nonnegative $\psi\in C_c^\infty((-c,c))$ and set $\psi_a(e^{ix})=\psi(x/a)$ in this coordinate, extended by zero. Its homogeneous $H^{1/2}(\T)$ seminorm is bounded independently of $0<a\ll1$. For example its Fourier coefficients are $a\widehat\psi(na)/(2\pi)$, with the real-line Fourier convention $\widehat\psi(\xi)=\int\psi(x)e^{-i\xi x}\,dx$; rapid decay bounds $\sum_{n\ne0}|n|a^2|\widehat\psi(na)|^2$ uniformly. Positivity of $\nu$ implies
\[
\int\psi_a\,d(\nu-f_tm)\ge-\int\psi_af_t\,dm\ge c_1ta.
\]
Sobolev duality on mass-zero measures and coercivity yield
$\mathcal E_t(\nu-f_tm,\nu-f_tm)\ge c_2t^2a^2$.

For the upper bound choose fixed $R_2>R_1>C$ sufficiently large. Expansion \eqref{eq:contactexpansion} shows, for small $t>0$, that $f_t$ is positive on
$A_a=\{R_1a\le|x|\le R_2a\}$ and that its mass $P_t$ there is at least $M_t=\int f_t^-\,dm$. Indeed $M_t\le C_1ta$, whereas the leading positive mass in this annulus is a fixed multiple of $ta\int_{R_1\le|y|\le R_2}(Ay^{2k}-B)\,dy$, which can be made larger. Set
\[
v_t=\left(f_t^- -\frac{M_t}{P_t}f_t\mathbf1_{A_a}\right)m.
\]
Then $v_t$ has mass zero, $f_tm+v_t$ is a probability, and its density correction is supported in $|x|\le R_2a$ and bounded by $C_2t$. Write that density as $t w_t(x/a)$, where $w_t$ is uniformly bounded, has fixed compact support, and has integral zero. In the circular energy, the change of variables $x=a\xi$, $y=a\zeta$ gives a factor $t^2a^2$. The constant $-\log a$ cancels because $\int w_t=0$, and
\[
-\log\frac{|e^{ia\xi}-e^{ia\zeta}|}{a}
=-\log|\xi-\zeta|+O(a^2)
\]
uniformly on the fixed square off the diagonal. The logarithmic singularity is integrable there. The smooth part of the graph kernel is bounded and contributes at most a constant times $\|v_t\|_{\rm TV}^2$. Consequently
$\mathcal E_t(v_t,v_t)\le C_3t^2a^2$.
Together with \eqref{eq:projectiondeficit} and uniform two-sided coercivity, this proves \eqref{eq:contactdeficit}.

The norm estimate is $o(t)$, so differentiability of $\mu_t$ at zero follows from that of $f_tm$. To justify the second derivative of $U$, rather than infer it from a bound on function values, use \eqref{eq:graphderivative}. Stationarity gives the same derivative formula for $U_{\rm sg}$, with $f_tm$ in place of $\mu_t$. The derivative of $H_{\varepsilon_*+t}$ is smooth, so its bilinear form is bounded on $H^{-1/2}\times H^{-1/2}$. The probabilities $\mu_t$ and signed densities $f_tm$ are uniformly bounded in that space. It follows that
\[
|\Delta'(t)|\le C\|\mu_t-f_tm\|_{-1/2}
=O(t^{1+1/(2k)})=o(t).
\]
Since $\Delta=0$ to the left, $\Delta''(0)=0$. Finally, if $\Delta$ were $C^3$ near zero, its vanishing on the left would imply $\Delta(t)=o(t^3)$ on the right, contradicting its lower bound in \eqref{eq:contactdeficit}, since $2+1/k\le3$.
\end{proof}

For a quadratic contact ($k=1$), the energy deficit has cubic order, while the equilibrium measure has an $H^{-1/2}$ correction of order $t^{3/2}$. The theorem asserts existence of $U''$ at the critical point, not $C^2$ regularity on a whole neighborhood or an asymptotic leading coefficient. Third-order transitions are familiar in logarithmic equilibrium problems with polynomial external fields; see Mart\'inez-Finkelshtein, Orive and Rakhmanov \cite[Sections 1.1 and 4]{MOR}. Here the deformation changes the two-variable interaction kernel. The proof uses its coercivity and the local contact of the signed density, without an explicit formula for the new support. The exponent in this estimate depends only on the order of contact.

The positivity condition has a finite sufficient test in terms of the coefficients of $P$. It is useful to remove the constant Fourier coefficient before expanding the logarithm; this allows the test to hold on an unbounded parameter interval.

\begin{proposition}[A coefficient test for positive equilibrium density]\label{prop:coefficientpositive}
Expand on $\T^2$
\[
|Q(z,w)|^2=c+W(z,w),\qquad
c=\sum_{k=1}^N k|a_k|^2,\qquad
W(z,w)=\sum_{(p,q)\ne(0,0)}w_{pq}z^pw^q,
\]
and set
\[
M=\sum_{p,q}|w_{pq}|,\qquad
N_1=\sum_{p,q}|p|\,|w_{pq}|,\qquad
\delta=\frac{\varepsilon}{1+\varepsilon c}.
\]
All these coefficient sums are finite. If
\begin{equation}\label{eq:coefficienttest}
\delta(M+2N_1)<1,
\end{equation}
then the equilibrium measure on $\Gamma_{\sqrt\varepsilon,P}$ is the pushforward of a strictly positive analytic density $f_\varepsilon m$. More precisely, with
\[
b_\varepsilon=\frac{\delta N_1}{1-\delta M}<\frac12,
\]
one has
\begin{equation}\label{eq:densitylower}
\|f_\varepsilon-1\|_\infty\le\frac{b_\varepsilon}{1-b_\varepsilon},
\qquad
f_\varepsilon\ge\frac{1-2b_\varepsilon}{1-b_\varepsilon}>0.
\end{equation}
In particular $M+2N_1\le c$ is sufficient for strict positivity at every finite $\varepsilon\ge0$. On the parameter range \eqref{eq:coefficienttest}, both $f_\varepsilon$ and $\log C_P(\varepsilon)$ depend real-analytically on $\varepsilon$ (with a local extension at zero).
\end{proposition}
\begin{proof}
For an absolutely convergent double Fourier series $A=\sum a_{pq}z^pw^q$, write
\[
\|A\|_{\mathcal A}=\sum|a_{pq}|,\qquad
\mathfrak d(A)=\sum|p|\,|a_{pq}|.
\]
Convolution of coefficients and $|p+p'|\le|p|+|p'|$ give
\[
\|AB\|_{\mathcal A}\le\|A\|_{\mathcal A}\|B\|_{\mathcal A},\qquad
\mathfrak d(AB)\le\mathfrak d(A)\|B\|_{\mathcal A}
+\|A\|_{\mathcal A}\mathfrak d(B).
\]
Consequently $\mathfrak d(W^j)\le jM^{j-1}N_1$. Since \eqref{eq:coefficienttest} implies $\delta M<1$, the expansion
\[
H_\varepsilon=\tfrac12\log(1+\varepsilon c)
+\tfrac12\sum_{j\ge1}\frac{(-1)^{j+1}\delta^jW^j}{j}
\]
converges in the norm $\|\cdot\|_{\mathcal A}+\mathfrak d(\cdot)$ and gives
\[
2\mathfrak d(H_\varepsilon)\le\frac{\delta N_1}{1-\delta M}=b_\varepsilon.
\]
The constant term is annihilated by $|D|$. Termwise integration and differentiation in the absolutely convergent Fourier series therefore show
\[
\|B_\varepsilon g\|_\infty
\le2\mathfrak d(H_\varepsilon)\|g\|_\infty
\le b_\varepsilon\|g\|_\infty.
\]
The Neumann series for $(I-B_\varepsilon)^{-1}1$ proves \eqref{eq:densitylower}; Proposition~\ref{prop:fullsupport} identifies this positive solution with the equilibrium density. If $M+2N_1\le c$, then $\delta(M+2N_1)\le\varepsilon c/(1+\varepsilon c)<1$. Analyticity of the density follows from Proposition~\ref{prop:fullsupport}. Its constant potential has value $-\iint H_\varepsilon(z,w)f_\varepsilon(w)\,dm(z)dm(w)$, since $L$ has zero mean. Thus
\[
\log C_P(\varepsilon)=\iint H_\varepsilon(z,w)f_\varepsilon(w)\,dm(z)dm(w),
\]
which proves the asserted analyticity of log-capacity.
\end{proof}

For a concrete mixed example, let $P(z)=a_0+az+bz^2$ with $a\ne0$. Put $A=|a|$ and $B=|b|$. Direct expansion gives
\[
c=A^2+2B^2,\qquad M=4AB+2B^2,\qquad N_1=2AB+2B^2.
\]
Hence the finite-parameter condition is
\begin{equation}\label{eq:quadraticpositive}
\varepsilon(8AB+4B^2-A^2)<1.
\end{equation}
In particular, if
\[
\frac{|b|}{|a|}\le\frac{\sqrt5-2}{2},
\]
the boundary equilibrium has a strictly positive analytic density for every $\lambda\in\CC$, and $\log C_P(\varepsilon)$ is locally real-analytic for every $\varepsilon\ge0$. For example, $P(z)=z+z^2/10$ gives
\[
b_\varepsilon=\frac{11\varepsilon}{50+30\varepsilon}<\frac{11}{30},
\qquad \frac8{19}\le f_\varepsilon\le\frac{30}{19}
\quad(\varepsilon\ge0).
\]
Here $f_\varepsilon(e^{i\theta})=1+(\varepsilon/5)\cos\theta+O(\varepsilon^2)$ at zero, so the example is not a uniform equilibrium arising from rotational symmetry. The test is only sufficient: for a pure quadratic the uniform density is equilibrium at every parameter by Proposition~\ref{prop:polyboundary}, whereas \eqref{eq:quadraticpositive} with $A=0$ certifies only $4\varepsilon B^2<1$. Failure of the coefficient test therefore does not imply loss of support.

D\k{a}browski and Orponen \cite[Theorem 1.3]{DO} prove absolute continuity of logarithmic equilibrium measures on the locally $C^{1,\alpha}$-regular parts of compact sets in $\R^d$. Their theorem applies to every boundary graph $\Gamma_{\lambda,P}$. Proposition~\ref{prop:polydensity} gives a smooth positive density and its explicit variation in the more restricted regime of a small polynomial graph.

For the quadratic graph below, normalized arclength remains an equilibrium measure, but the logarithm of capacity is not harmonic.

\begin{proposition}[Capacity of a quadratic graph]\label{prop:graph}
For $\lambda\in\CC$ let $G_\lambda=\{(z,\lambda z^2):|z|\le1\}$. Then
\[
\Clog(G_\lambda)=\frac{1+\sqrt{1+4|\lambda|^2}}2.
\]
The same value holds for its boundary graph. The pushforward of normalized arclength on $\T$ is an equilibrium measure for both sets. In particular,
$\log\Clog(G_\lambda)=|\lambda|^2+O(|\lambda|^4)$ at zero.
\end{proposition}
\begin{proof}
Proposition~\ref{prop:polyboundary} gives the equilibrium measure. Put $r=|\lambda|$,
\[
c=\frac{1+2r^2+\sqrt{1+4r^2}}2,\qquad q=\frac{r^2}{c}<1.
\]
Since $1+2r^2+2r^2\cos\theta=c|1+qe^{i\theta}|^2$, formula \eqref{eq:monomialcapacity} and the mean-value property for $\log|1+qz|$ give
\[
\log\Clog(G_\lambda)=\tfrac12\log c.
\]
Now $\sqrt c=(1+\sqrt{1+4r^2})/2$, yielding the formula and its expansion.
\end{proof}

\subsection{Examples and limits of rigidity}

We conclude the examples by returning to the scope of the harmonicity theorem. The first example shows why its rigidity consequence excludes a complex affine line. The second shows that the subharmonicity used in the logarithmic argument has no universal Newtonian counterpart.

The complex-line alternative in Corollary~\ref{cor:rigidity} cannot be removed. For $K=\T\times\{0\}$, $0<q<1$ and $F_\lambda(z,0)=(z+q\lambda/z,0)$, injectivity follows from $|zw|=1>q|\lambda|$, the exterior map $z\mapsto z+q\lambda/z$ is conformal on $|z|>1$ and normalized at infinity, and the exterior-map formula for planar logarithmic capacity \cite[Ch.~5]{Ransford} gives $\Clog(K_\lambda)=1$. For $\lambda\ne0$ this motion is not a similarity, since $z+q\lambda/z=az+b$ on $\T$ would give the impossible polynomial identity $(1-a)z^2-bz+q\lambda=0$.

\begin{proposition}\label{prop:newton}
Neither Newtonian capacity nor its logarithm is universally subharmonic or universally superharmonic under holomorphic motions in $\CC^2$. Let $B$ be the closed unit ball. The motion $F_\lambda(z)=z+\lambda\overline z$ satisfies
\begin{equation}\label{eq:squeeze}
 \frac{\Rcap_2(F_\lambda(B))}{\Rcap_2(B)}
 =\frac{|\lambda|}{\arctanh|\lambda|}
 =1-\frac{|\lambda|^2}{3}+O(|\lambda|^4),
\end{equation}
with value one at zero, so both capacity and log-capacity fail to be subharmonic. Other linear holomorphic motions make each fail to be superharmonic.
\end{proposition}
\begin{proof}
For an ellipsoid in $\R^4$ with semiaxes $a_1,\dots,a_4$ the classical Newtonian formula gives, after division by the unit-ball capacity,
\begin{equation}\label{eq:ellipsoid}
 \frac{\Rcap_2(\mathcal E(a_1,a_2,a_3,a_4))}{\Rcap_2(B)}
 =\Bigl[\int_0^\infty\prod_{j=1}^4(a_j^2+t)^{-1/2}\,dt\Bigr]^{-1},
\end{equation}
see \cite[equations (8)--(10)]{BB}; the conversion factor cancels in the ratio. For $F_\lambda(z)=z+\lambda\overline z$ injectivity follows from $|F_\lambda(z)-F_\lambda(w)|\ge(1-|\lambda|)|z-w|$. If $\lambda=re^{i\theta}$, the substitution $z=e^{i\theta/2}w$ shows that the image ellipsoid is a rotation of the one for $r$, with axes $1+r,1+r,1-r,1-r$; the integral in \eqref{eq:ellipsoid} is then
\[
 \int_0^\infty\frac{dt}{\bigl((1+r)^2+t\bigr)\bigl((1-r)^2+t\bigr)}
 =\frac{\arctanh r}{r},
\]
which gives \eqref{eq:squeeze}. Since $\arctanh r>r$, both the capacity and its logarithm have on every small parameter circle a value strictly smaller than the central value, so neither satisfies the sub-mean inequality.

For superharmonicity, the dilation $z\mapsto(1+\lambda)z$ gives $\Rcap_2(B)|1+\lambda|^2$, whose parameter Laplacian is $4\Rcap_2(B)>0$. For the logarithm use instead $G_\lambda(z_1,z_2)=((1+\lambda)z_1,z_2)$, which is even holomorphic in the spatial variables. With $t=\log|1+\lambda|$, a harmonic function near zero with $|\nabla t(0)|=1$, formula \eqref{eq:ellipsoid} with axes $e^t,e^t,1,1$ gives
\[
 \frac{\Rcap_2(G_\lambda(B))}{\Rcap_2(B)}=\frac{e^{2t}-1}{2t}=e^t\frac{\sinh t}{t},
\]
so the logarithm of the capacity ratio equals $t+t^2/6+O(t^4)$. By the chain rule and $\Delta t=0$,
\[
 \Delta_\lambda\log\Rcap_2(G_\lambda(B))\big|_{\lambda=0}=\tfrac13>0 .
\]
\end{proof}

\begin{remark}\label{rem:hartogs}
The function class defining analytic capacity has no direct higher-dimensional analogue: for $m\ge2$ and compact $K\subset\CC^m$, every bounded holomorphic function on the unbounded component of $\CC^m\setminus K$ is constant, by the Hartogs extension theorem \cite{Krantz}. The capacities \eqref{eq:harmdef}, which are defined through the Laplacian rather than through holomorphic functions, avoid this obstruction.
\end{remark}

An isolated point has zero mass for every finite-energy measure. Moving such a point gives a counterexample to an all-pairs version of Theorem~\ref{thm:equality}.

\begin{proposition}\label{prop:isolated}
There is a holomorphic motion of a compact set $K\subset\CC^2$ for which $\Vlog(K_\lambda)$ is finite and constant, but $\lambda\mapsto\log|F_\lambda(x)-F_\lambda(y)|$ is not harmonic for some distinct $x,y\in K$.
\end{proposition}
\begin{proof}
Let $D_0=\{(z,0):|z|\le1\}$, $p=(3,0)$ and $K=D_0\cup\{p\}$. Keep $D_0$ fixed and set $F_\lambda(p)=(3,\lambda)$; the point stays separated from $D_0$, so this is a holomorphic motion based at the identity. A probability measure giving positive mass to the isolated point has infinite logarithmic energy, because its diagonal atom has infinite self-energy and the kernel is bounded below on $K$. All finite-energy competitors are therefore supported on $D_0$, and
\[
 \Vlog(K_\lambda)=\Vlog(D_0)=0,\qquad \Clog(K_\lambda)=1,
\]
with the usual unit-disk normalization \cite{Ransford}. However, for $q=(0,0)$,
\[
 \log|F_\lambda(p)-F_\lambda(q)|=\tfrac12\log(9+|\lambda|^2),
 \qquad
 \Delta_\lambda\bigl(\tfrac12\log(9+|\lambda|^2)\bigr)=\frac{18}{(9+|\lambda|^2)^2}>0,
\]
so the minimum energy is constant while this pairwise distance is not harmonic.
\end{proof}

\begin{remark}\label{rem:scope}
In the proof of \cite[Theorem 4.1]{P23}, the mean-value equality for the logarithmic distance is first obtained $\nu_0\otimes\nu_0$-almost everywhere. Continuity extends it to distinct pairs in $\supp\nu_0$, but not to pairs outside that support. Proposition~\ref{prop:isolated} exhibits this distinction. Theorem~\ref{thm:equality} gives the corresponding necessary and sufficient condition on the equilibrium support.
\end{remark}

\subsection{Scope and further questions}

Theorem~\ref{thm:logjump} rules out general logarithmic continuity for the jointly continuous motions used here. The locally uniform lower H\"older condition in Proposition~\ref{prop:criterion} restores continuity. It would be useful to identify which more restrictive notions of higher-dimensional motion, including those studied in \cite{ABR}, supply this estimate.

For Riesz capacity, Theorem~\ref{thm:rieszjump} excludes a criterion depending only on the dimension of the image sets. Relative mass estimates and regular subsets carrying equilibrium mass give weaker sufficient hypotheses than global Ahlfors regularity. Arbitrary compact sets with $0<\HH^q(K)<\infty$ remain outside these criteria. The quantitative estimate in Proposition~\ref{prop:modulus} requires uniform higher energy of the equilibrium measures; deriving such bounds from weaker geometric assumptions remains a further question.

For polynomial graphs, Proposition~\ref{prop:coefficientpositive} guarantees strict positivity. A coefficient criterion that also detects the onset of support loss would complement the conditional estimate in Theorem~\ref{thm:contactorder}. The stability theorem assumes $C^{2,\alpha}$ spatial regularity; lowering this further to $C^{1,\alpha}$ would require estimates beyond the Sobolev gain used in \eqref{eq:kernelgain}.

For Lipschitz harmonic capacity, Garnett, Prat and Tolsa \cite{GPT} established bi-Lipschitz comparisons for a class of Cantor sets. D\k{a}browski and Tolsa \cite[Corollary 1.5 and the subsequent paragraph in the preprint version]{DT} proved the general comparison $\kappa_d(\phi(E))\asymp\kappa_d(E)$ for compact $E\subset\R^d$ and bi-Lipschitz maps $\phi:\R^d\to\R^d$, with constants depending only on dimension and the bi-Lipschitz constant. See also \cite[Corollary 5.3 and the following paragraph]{T26}. These estimates do not by themselves imply convergence of capacities as the maps tend to the identity. Proposition~\ref{prop:stability} uses direct product inclusions, which apply to both harmonic capacities.

\medskip

\noindent{\bf Formal verification of the discrete estimates.}
\par
The companion file was checked with Lean 4.19.0, using only the standard distribution. The declarations \texttt{level\_step} and \texttt{budget} prove strict growth of the insertion levels and the integer inequality $2^jL_j\le2^{N_j}$ in \eqref{eq:insertionbudget}. The declaration \texttt{dyadic\_identity} checks the exact finite summation underlying \eqref{eq:logbaseenergy}: if $c_i$ is the cost inserted at level $i$ (zero at unused levels) and $P_n=\sum_{i=1}^n c_i$, then
\[
 \sum_{n=1}^N 2^{-n}P_n+2^{-N}P_N
       =2\sum_{i=1}^N 2^{-i}c_i .
\]
In particular the finite weighted energy sums are uniformly bounded by twice the insertion budget. Finally, \texttt{cylinder\_bound} proves $(\sum_i x_i)^2\le n\sum_i x_i^2$ for every list of $n$ integers. Clearing denominators gives the rational inequality, and continuity gives the real one used in the polarity proof and in \eqref{eq:treeenergy}. These checks concern the finite estimates. The passage to measures and infinite series, the holomorphic extension, and the equilibrium arguments are proved in the text. To reproduce the checks, run \texttt{lean CapacityMotions33.lean}.

\medskip

\noindent{\bf Use of artificial intelligence.}

The author used OpenAI ChatGPT to develop and refine the capacity constructions, draft and check intermediate proof arguments, write the Lean verification code, and edit the exposition. The author is responsible for the mathematical content and the final version of the manuscript.

\medskip

\noindent{\bf Competing Interests}

The author declares no competing interests.


\begin{thebibliography}{99}

\bibitem{ABR}
K.~Astala, Z.~Balogh and H.~M.~Reimann,
Lempert mappings and holomorphic motions in $\CC^n$,
\emph{Ast\'erisque} \textbf{261} (2000), 1--12.

\bibitem{ACTUV}
K.~Astala, A.~Clop, X.~Tolsa, I.~Uriarte-Tuero and J.~Verdera,
Quasiconformal distortion of Riesz capacities and Hausdorff measures in the plane,
\emph{Amer. J. Math.} \textbf{135} (2013), 17--52.

\bibitem{AIM}
K.~Astala, T.~Iwaniec and G.~Martin,
\emph{Elliptic Partial Differential Equations and Quasiconformal Mappings in the Plane},
Princeton Mathematical Series 48, Princeton University Press, Princeton, NJ, 2009.

\bibitem{BB}
M.~van den Berg and G.~Buttazzo,
On capacity and torsional rigidity,
\emph{Bull. Lond. Math. Soc.} \textbf{53} (2021), 347--359.

\bibitem{CPV}
J.~Cuf\'i, A.~C.~Ponce and J.~Verdera,
The precise representative for the gradient of the Riesz potential of a finite measure,
\emph{J. Lond. Math. Soc.} (2) \textbf{106} (2022), 1603--1627.

\bibitem{DO}
D.~D\k{a}browski and T.~Orponen,
On the logarithmic equilibrium measure on curves,
preprint (2025), \href{https://arxiv.org/abs/2506.07752}{arXiv:2506.07752}.

\bibitem{DT}
D.~D\k{a}browski and X.~Tolsa,
The measures with $L^2$-bounded Riesz transform and the Painlev\'e problem,
\emph{Mem. Amer. Math. Soc.} \textbf{321} (2026), no.~1634, v+140 pp.
\href{https://doi.org/10.1090/memo/1634}{doi:10.1090/memo/1634}.
Preprint version: \href{https://arxiv.org/abs/2402.08615v2}{arXiv:2402.08615v2}.

\bibitem{GPT}
J.~Garnett, L.~Prat and X.~Tolsa,
Lipschitz harmonic capacity and bilipschitz images of Cantor sets,
\emph{Math. Res. Lett.} \textbf{13} (2006), 865--884.
\href{https://doi.org/10.4310/MRL.2006.v13.n6.a3}{doi:10.4310/MRL.2006.v13.n6.a3}.

\bibitem{HSS}
D.~P.~Hardin, E.~B.~Saff and H.~Stahl,
Support of the logarithmic equilibrium measure on sets of revolution in $\R^3$,
\emph{J. Math. Phys.} \textbf{48} (2007), no.~2, 022901, 14 pp.
\href{https://doi.org/10.1063/1.2435084}{doi:10.1063/1.2435084}.

\bibitem{Krantz}
S.~G.~Krantz,
\emph{Function Theory of Several Complex Variables}, second ed.,
Wadsworth \& Brooks/Cole, Pacific Grove, CA, 1992.

\bibitem{Landkof}
N.~S.~Landkof,
\emph{Foundations of Modern Potential Theory},
Grundlehren der mathematischen Wissenschaften 180, Springer-Verlag, Berlin, 1972.

\bibitem{MSS}
R.~Ma\~n\'e, P.~Sad and D.~Sullivan,
On the dynamics of rational maps,
\emph{Ann. Sci. \'{E}cole Norm. Sup.} (4) \textbf{16} (1983), 193--217.

\bibitem{MOR}
A.~Mart\'inez-Finkelshtein, R.~Orive and E.~A.~Rakhmanov,
Phase transitions and equilibrium measures in random matrix models,
\emph{Comm. Math. Phys.} \textbf{333} (2015), 1109--1173.

\bibitem{MP}
P.~Mattila and P.~V.~Paramonov,
On geometric properties of harmonic $\mathrm{Lip}_1$-capacity,
\emph{Pacific J. Math.} \textbf{171} (1995), 469--491.

\bibitem{PI}
S.~Pouliasis,
Condenser energy under holomorphic motions,
\emph{Illinois J. Math.} \textbf{55} (2011), 1119--1134.

\bibitem{PC}
S.~Pouliasis,
Continuity of condenser capacity under holomorphic motions,
\emph{Canad. Math. Bull.} \textbf{64} (2021), 340--348.

\bibitem{P23}
S.~Pouliasis,
Logarithmic capacity under holomorphic motions in higher dimensions,
\emph{J. Math. Anal. Appl.} \textbf{527} (2023), 127546.

\bibitem{Ransford}
T.~Ransford,
\emph{Potential Theory in the Complex Plane},
London Mathematical Society Student Texts 28,
Cambridge University Press, Cambridge, 1995.

\bibitem{RYA}
T.~Ransford, M.~Younsi and W.-H.~Ai,
Continuity of capacity of a holomorphic motion,
\emph{Adv. Math.} \textbf{374} (2020), 107376.

\bibitem{Saff}
E.~B.~Saff,
Logarithmic potential theory with applications to approximation theory,
\emph{Surv. Approx. Theory} \textbf{5} (2010), 165--200.

\bibitem{Slodkowski}
Z.~S\l{}odkowski,
Holomorphic motions and polynomial hulls,
\emph{Proc. Amer. Math. Soc.} \textbf{111} (1991), 347--355.

\bibitem{ST}
D.~P.~Sullivan and W.~P.~Thurston,
Extending holomorphic motions,
\emph{Acta Math.} \textbf{157} (1986), 243--257.

\bibitem{T03}
X.~Tolsa,
Painlev\'e's problem and the semiadditivity of analytic capacity,
\emph{Acta Math.} \textbf{190} (2003), 105--149.

\bibitem{T04}
X.~Tolsa,
The semiadditivity of continuous analytic capacity and the inner boundary conjecture,
\emph{Amer. J. Math.} \textbf{126} (2004), 523--567.

\bibitem{T05}
X.~Tolsa,
Bilipschitz maps, analytic capacity, and the Cauchy integral,
\emph{Ann. of Math.} (2) \textbf{162} (2005), 1243--1304.

\bibitem{T26}
X.~Tolsa,
Interactions between quantitative rectifiability, singular integrals, and boundary value problems for harmonic functions,
preprint, arXiv:2607.16457v2, 2026.

\bibitem{Y25}
M.~Younsi,
Continuous analytic capacity and holomorphic motions,
\emph{Proc. Amer. Math. Soc. Ser. B} \textbf{12} (2025), 118--133.

\end{thebibliography}
\end{document}